\documentclass[11pt,a4paper,reqno,twoside]{amsart}
\usepackage[T1]{fontenc}
\usepackage[sc]{mathpazo}
\usepackage{amsmath,amssymb,mathtools}
\usepackage[protrusion=true,expansion=false]{microtype}
\usepackage[a4paper,textwidth=158mm,top=30mm,bottom=30mm,
            headheight=15pt,headsep=17pt,footskip=32pt]{geometry}
\usepackage{xcolor}
\definecolor{ink}{RGB}{23,60,85}
\usepackage[colorlinks=true,linkcolor=ink,citecolor=ink,urlcolor=ink,
            pdfdisplaydoctitle=true,bookmarksnumbered=true]{hyperref}
\usepackage{bookmark}
\hypersetup{pdftitle={Ext-orthogonality and Gorenstein modules},
            pdfauthor={Xiaolei Zhang and Guocheng Dai},
            pdfsubject={Definable closure, Noetherian PI rings and a Noetherian counterexample},
            pdfkeywords={Gorenstein projective, Gorenstein flat, PI ring, quantum torus}}
\allowdisplaybreaks[1]
\makeatletter
\def\ps@runningpaper{%
  \let\@oddfoot\@empty \let\@evenfoot\@empty
  \def\@oddhead{\hfil\small\scshape Ext-orthogonality and Gorenstein modules\hfil
        \llap{\normalfont\small\thepage}}%
  \def\@evenhead{\rlap{\normalfont\small\thepage}\hfil
        \small\scshape Xiaolei Zhang and Guocheng Dai\hfil}%
}
\makeatother
\newtheorem{mainthm}{Theorem}

\newtheorem{thm}{Theorem}[section]
\newtheorem{prop}[thm]{Proposition}
\newtheorem{lem}[thm]{Lemma}
\newtheorem{cor}[thm]{Corollary}
\theoremstyle{definition}
\newtheorem{ex}[thm]{Example}
\newtheorem{rem}[thm]{Remark}
\numberwithin{equation}{section}
\newcommand{\GP}{\mathcal{GP}}
\newcommand{\GF}{\mathcal{GF}}
\newcommand{\PGF}{\mathcal{PGF}}
\newcommand{\A}{\mathcal{A}}
\newcommand{\W}{\mathcal{W}}
\newcommand{\D}{\mathbf{D}}
\newcommand{\Ab}{\mathbf{Ab}}
\newcommand{\op}{\mathrm{op}}
\newcommand{\Z}{\mathbb{Z}}
\newcommand{\Q}{\mathbb{Q}}
\newcommand{\N}{\mathbb{N}}
\newcommand{\bM}{\mathfrak{m}}
\newcommand{\bN}{\mathfrak{n}}
\newcommand{\bP}{\mathfrak{p}}
\newcommand{\tn}{\otimes}
\newcommand{\til}[1]{\widetilde{#1}}
\newcommand{\mods}{\operatorname{mod}\!-\!}
\newcommand{\coh}{\mathrm H}
\newcommand{\arxiv}[1]{\href{https://arxiv.org/abs/#1}{arXiv:#1}}
\DeclareMathOperator{\Hom}{Hom}
\DeclareMathOperator{\Ext}{Ext}
\DeclareMathOperator{\Tor}{Tor}
\DeclareMathOperator{\End}{End}
\DeclareMathOperator{\Ind}{Ind}
\DeclareMathOperator{\Lex}{Lex}
\DeclareMathOperator{\coker}{coker}
\DeclareMathOperator{\im}{im}
\DeclareMathOperator{\Frac}{Frac}
\DeclareMathOperator{\Gfd}{Gfd}
\DeclareMathOperator*{\holim}{holim}
\newcommand{\dprod}{\mathop{\prod}\nolimits^{\mathbf R}}
\newcommand{\calU}{\mathcal U}
\newcommand{\Nzero}{\mathbb{N}_0}

\newtheorem{criterion}[thm]{Criterion}
\DeclareMathOperator{\supp}{supp}
\DeclareMathOperator{\Def}{Def}
\DeclareMathOperator{\silp}{silp}
\DeclareMathOperator{\spli}{spli}
\DeclareMathOperator{\sfli}{sfli}
\DeclareMathOperator{\FPD}{FPD}
\newcommand{\ab}{\mathbb Z}

\newcommand{\mm}{\mathfrak m}
\newcommand{\ka}{\kappa}
\newcommand{\bD}{\overline{D}}
\newcommand{\powfin}[1]{[#1]^{<\omega}}
\newcommand{\CZ}{\mathcal C}
\newcommand{\bL}{\mathbf L}
\newcommand{\Tot}{\operatorname{Tot}}
\newcommand{\bT}{\mathbf T}
\title{Ext-orthogonality and Gorenstein modules}
\author{Xiaolei Zhang}
\address{School of Mathematics and Statistics, Tianshui Normal University,
Tianshui 741001, China}
\author{Guocheng Dai}
\address{School of Mathematical Sciences, Sichuan Normal University,
Chengdu 610066, China}

\begin{document}
\begin{abstract}
Let \(M\) have a projective resolution whose terms are generated by
at most \(\kappa=\aleph_m\) elements, where \(m<\omega\).
If \(\Ext_R^i(M,D^{(\kappa)})=0\) for every \(i>0\), then the same
vanishing holds for every module in the definable closure of \(D\).
We show that a Gorenstein projective module is projectively coresolved
Gorenstein flat if each term of a projective resolution has fewer
than \(\aleph_\omega\) generators. Over a two-sided Noetherian PI
ring no bound on the resolution is needed. We also construct a
two-sided Noetherian ring of cardinality \(\aleph_\omega\) and a
strongly Gorenstein projective module requiring exactly \(\aleph_\omega\)
generators and infinite Gorenstein flat dimension.
Both cardinal bounds are sharp.
\end{abstract}
\maketitle

\section{Introduction}\label{sec:intro}

Let \(P\) be a complex of projective left modules over a ring \(R\).
Suppose that \(\Hom_R(P,Q)\) is acyclic for every projective module
\(Q\). When can we replace \(Q\) by an arbitrary flat module?
There is a simple reason to ask this question. Every flat module is
a direct limit of finite free modules \cite{Laz}, yet the terms of
\(\Hom_R(P,-)\) need not commute with direct limits. The problem
already arises in trying to solve a single system of linear equations.

If \(P\) itself is acyclic, the hypothesis says that \(P\) is
\emph{totally acyclic}. Its cycles are then Gorenstein projective.
Holm asked whether every Gorenstein projective module is Gorenstein
flat \cite[Remark~4.5]{HolmThesis}. This asks for an acyclic complex
of flats that has the given module as a cycle and stays acyclic
after tensoring with any injective right module. If its terms can
be chosen projective, the cycle is called \emph{projectively coresolved
Gorenstein flat}, or PGF. We use \(\GP(R),\GF(R)\) and \(\PGF(R)\)
for the three classes. By \cite[Theorem~4.4]{SS} and
\cite[Theorem~3]{Iacob},
\[
 \PGF(R)\subseteq\GP(R)\cap\GF(R),\qquad
 \GP(R)\subseteq\GF(R)\ \Longleftrightarrow\ \GP(R)=\PGF(R).
\]

Holm obtained a positive answer for right coherent rings of finite
big left finitistic projective dimension \cite[Proposition~3.4]{Holm}.
For related results in the commutative case see \cite{CK,MS}.
More recently, C.~Zhang constructed a counterexample over a
commutative coherent algebra over any field
\cite[Theorem~1.1]{ZhangComm}. Hua, Li and Zhang proved the equality
for algebras finite over a commutative Noetherian ring \cite{HLZ}.
These results leave two questions. How many generators must a
counterexample have? Can the ring be Noetherian?

\subsection*{Bounds on a resolution}
Write \(\bD=\Def(D)\) for the definable closure of a module \(D\).
It is the smallest class containing \(D\) and closed under products,
direct limits and pure submodules. For an infinite cardinal \(\ka\),
a module is \emph{strongly \(\ka\)-presented} if it admits a projective
resolution in which each term is generated by at most \(\ka\) elements.
The case \(\kappa=\aleph_1\) of the equivalence below was proved in
\cite{DZ}.

\begin{mainthm}\label{intro:transfer}
Let \(\ka=\aleph_m\) with \(m<\omega\), and let \(M\) be strongly
\(\ka\)-presented. For every module \(D\) one has
\[
 \Ext_R^{\geq1}(M,D^{(\ka)})=0
 \quad\Longleftrightarrow\quad
 \Ext_R^{\geq1}(M,N)=0\quad\text{for all }N\in\bD .
\]
For vanishing on the right through degree \(r\geq1\), it suffices to
have vanishing on the left through degree \(r+\binom{m+2}{2}\).
\end{mainthm}

We prove a version for complexes in Theorem~\ref{thm:finite}.
Its first step is local in the resolution. Finitely many values of
a map on a syzygy can be tested against finitely many relations.
Proposition~\ref{prop:detection} bounds the number of cohomological
degrees needed for this step in terms of the number of relations alone. This distinction
will let us vary the cardinal from one degree to the next.

\begin{mainthm}\label{intro:gp}
Let \(M\) be a Gorenstein projective module over an arbitrary ring.
If \(M\) has a projective resolution in which each term is generated
by fewer than \(\aleph_\omega\) elements, then \(M\) is PGF.
In particular, over a left Noetherian ring every Gorenstein projective
module generated by fewer than \(\aleph_\omega\) elements is PGF.
\end{mainthm}

Theorem~\ref{thm:filtration} gives a description for modules of
arbitrary size over a left \(\aleph_m\)-coherent ring. Over a left
Noetherian ring it says that a module is PGF precisely when it has
a filtration by countably generated Gorenstein projectives.

\subsection*{Bounds on the ring}
Here and below, \emph{Noetherian} means left and right Noetherian
unless a side is specified. For PI rings we use polynomial identities
over the integers with a coefficient equal to \(1\).

\begin{mainthm}\label{thm:A}
Let \(R\) be a Noetherian PI ring and \(P\) a complex of projective
left \(R\)-modules. If \(\Hom_R(P,R^{(\N)})\) is acyclic, then
\(\Hom_R(P,F)\) is acyclic for every flat left module \(F\), and
\(J\tn_R P\) is acyclic for every injective right module \(J\).
In particular,
\[
                         \boxed{\PGF(R)=\GP(R).}
\]
\end{mainthm}

The complex \(P\) need not be acyclic. For a projective resolution
of a module \(M\), the hypothesis includes \(\Hom_R(M,R^{(\N)})=0\).
This degree-zero condition will be important in the counterexample.

A Noetherian PI ring need not be finite over its center. Its center
can even fail to be Noetherian, as in Example~\ref{ex:center}.
Posner's theorem supplies a finite central algebra after passing to
a prime factor and inverting a central element. The difficulty is
that tensoring \(P\) with the prime factor can destroy exactness.
We keep \(P\) fixed and let the prime factor act on the target
of a Hom functor. To carry out the local argument of \cite{HLZ}
in this setting we need a finiteness theorem for the action on Ext
and a comparison with products in a derived category. These are
Proposition~\ref{prop:extfinite} and Lemma~\ref{lem:products}.

\begin{mainthm}\label{thm:B}
There is a simple Noetherian domain \(A\) with center a field \(k\)
of characteristic zero such that
\[
    R=A[u,v]/(u,v)^2,\qquad u,v\ \text{central},
\]
is a noncommutative Noetherian ring of cardinality \(\aleph_\omega\).
There exist a strongly Gorenstein projective left \(R\)-module \(M\)
and an injective right \(R\)-module \(J\) such that
\[
 \mu_R(M)=\aleph_\omega,\qquad
 \Tor_i^R(J,M)\ne0\quad(i\ge1).
\]
Consequently \(\Gfd_R M=\infty\) and
\[
 \boxed{\PGF(R)\subsetneq\GP(R),\qquad \GP(R)\not\subseteq\GF(R).}
\]
Both \(|R|\) and \(\mu_R(M)\) are least possible among such
Noetherian examples.
\end{mainthm}

Here \(\mu_R(M)\) denotes the least cardinality of a generating set,
and \(\Gfd_R M\) is the least length of a Gorenstein flat resolution,
with value \(\infty\) if there is no finite one. A strongly Gorenstein
projective module is a cycle of a totally acyclic complex with a single
repeated differential \cite{BM}. The ring in Theorem~\ref{thm:B}
works for every prescribed number of generators at least
\(\aleph_\omega\) (Corollary~\ref{cor:samesize}).

\subsection*{How the two questions are related}
Take \(D=R\) in Theorem~\ref{intro:transfer}. Every flat module
belongs to \(\overline R\), and equality with the class of flats
holds when \(R\) is right coherent \cite{Chase,Laz}. The obstruction
we use is a nonzero flat module \(X\) such that
\[
                \Ext_R^i(X,Q)=0
             \qquad(i\ge0,\ Q\text{ projective}).
\]
For a free epimorphism \(L\to X\) the kernel is flat, and the map
cannot split since \(\Hom_R(X,L)=0\). Thus the vanishing fails for a flat target in degree one.
Over a Noetherian PI ring, Theorem~\ref{thm:A} rules out such an
\(X\) by taking \(F=X\) in degree zero. Over the domain \(A\)
of Theorem~\ref{thm:B}, its division ring of fractions is such a module.

Sections~\ref{sec:transfer}--\ref{sec:gp} treat the size of a resolution.
Sections~\ref{sec:functors}--\ref{sec:PI} prove the result for PI rings.
In Section~\ref{sec:periodic} we give an integral version of Zhang's
construction \cite{ZhangComm}. For any complex \(P\) of projectives
over any ring, it shows that acyclicity of \(J\tn_R P\) for all
injective \(J\) is equivalent to acyclicity of \(\Hom_R(P,N)\)
for all \(N\in\overline R\). Corollary~\ref{cor:equiv} brings the
two parts of the paper together by giving a single free module
that tests these conditions in each of our two settings.
Sections~\ref{sec:torus} and~\ref{sec:vanishing} construct the domain
and compute the required Ext groups.

\subsection*{Notation}
Rings are associative with identity. Modules are unital left modules
unless indicated otherwise. We write \(D^{(I)}\) for a sum, \(D^I\)
for a product and \(D^+=\Hom_{\Z}(D,\Q/\Z)\). We use
\(\Ext^0=\Hom\) and write \({}^\perp\mathcal D\) for vanishing of
all positive Ext groups against the members of \(\mathcal D\).
Tensor products of complexes use sums along diagonals, and Hom
complexes use products.

\section{Finite sets of relations}\label{sec:transfer}

An infinite system of equations may have a solution for every finite
subsystem and still have no solution in the given module. For example,
let \(p\) be a prime and let \(\Z_p\) denote the \(p\)-adic integers.
The equations \(x_i-px_{i+1}=d_i\), \(i\ge0\), can be solved in
\(\Z_p\) by summing the series \(\sum_{j\ge0}p^jd_{i+j}\).
In \(\Z_p^{(\omega)}\) take \(d_i\) to be the \(i\)-th unit vector.
Every finite subsystem has a solution, but the \(j\)-th coordinate
of \(x_0\) would have to be \(p^j\) for every \(j\), by \(p\)-adic
separatedness. The usual telescope presentation of \(\Z[1/p]\) gives
\[
  \Ext^1_{\Z}(\Z[1/p],\Z_p)=0,\qquad
  \Ext^1_{\Z}(\Z[1/p],\Z_p^{(\omega)})\ne0 .
\]
This explains the direct sum in Theorem~\ref{intro:transfer}.
Our first task is to use vanishing against a direct sum to control
which finite tuples extend to solutions.

For an infinite cardinal \(\ka\), the terms \(\ka\)-generated and
\(\ka\)-presented mean that the numbers of generators, or of
generators and relations, respectively, are at most \(\ka\).
We write \(<\ka\)-presented when both numbers are strictly less than
\(\ka\). A \(\ka\)-generated projective module \(Q\) satisfies
\(Q\oplus R^{(\ka)}\cong R^{(\ka)}\), as one sees by writing
\(R^{(\ka)}\) as a countable direct sum of copies of itself.
Adding split complexes in adjacent degrees therefore gives a free
resolution with the same bound for every strongly
\(\ka\)-presented module.

\subsection{Strict stationarity}
We recall a description of strict stationarity in terms of generators
and relations \cite{AH}. Fix a free presentation
\begin{equation}\label{eq:presentation}
 R^{(J)}\xrightarrow{u}F=R^{(I)}\xrightarrow{\pi}X\longrightarrow0.
\end{equation}
For \(S\subseteq I\) finite, let \(V_S(X,B)\subseteq B^S\) be the
tuples induced by maps \(X\to B\). We say that \(X\) is
\emph{strictly \(B\)-stationary} if for each such \(S\) there is a
finite \(T\subseteq J\) with
\begin{equation}\label{eq:str}
 V_S(X,B)=\{f|_S:f:F\to B,\ (fu)|_T=0\}.
\end{equation}
For a class of modules the condition is imposed for each member.
This is the strict Mittag--Leffler condition on the inverse Hom
system for the directed presentation obtained by taking finitely
many generators and finitely many relations supported on them
\cite[Section~8]{AH}. Here and below a basis element and its
index are denoted by the same letter.

We shall apply \eqref{eq:str} to successive syzygies.
It is convenient to work with complexes, since a quotient of two
subcomplexes of a resolution need not be exact.
Let \(P\) be a chain complex of free left \(R\)-modules in nonnegative
degrees, with differentials \(\partial_q:P_q\to P_{q-1}\), and bases
\(I_q\) for \(P_q\). We use the notation
\[
 Z^q(P,N)=\{f:P_q\to N\mid f\partial_{q+1}=0\},
 \qquad H^q(P,N)=H^q\Hom_R(P,N).
\]
Thus \(Z^0(P,N)=H^0(P,N)\). Write \(f|_S\) for the tuple of values of
\(f\) on \(S\subseteq I_q\).
In this notation \(Z^q(P,D)\) is naturally isomorphic to
\(\Hom_R(\coker\partial_{q+1},D)\).

\subsection{The countable case and its higher analogues}
Consider first a countable basis \(I_{q+1}\), and suppose that
\(H^{q+1}(P,D^{(\omega)})=0\). Write \(I_{q+1}=\bigcup_n T_n\)
with the \(T_n\) finite and increasing. If no \(T_n\) works in
\eqref{eq:str} for a fixed finite set \(S\subseteq I_q\), choose
\(f_n:P_q\to D\) killing \(\partial_{q+1}T_n\) such that
\(f_n|_S\notin Z^q(P,D)|_S\). The map
\[
 P_{q+1}\longrightarrow D^{(\omega)},\qquad
 x\longmapsto (f_n\partial_{q+1}(x))_{n<\omega}
\]
is well defined and is a cocycle. Write it as \(g\partial_{q+1}\).
Since \(S\) is finite, some coordinate \(g_n\) of \(g\) vanishes on
\(S\). Now \(f_n-g_n\) is a cocycle agreeing with \(f_n\) on \(S\),
a contradiction.

Suppose now that \(|I_{q+1}|=\aleph_m\) with \(0<m<\omega\).
There is no increasing sequence of finite sets exhausting \(I_{q+1}\).
We replace the sequence
\((T_n)\) by a family indexed by the \((m+1)\)-element subsets of
\(\aleph_m\). The next three lemmas give the construction.

In the countable argument each relation eventually appears in the
sets \(T_n\). The replacement for this fact will be a contraction
at the vertex corresponding to that relation. The choice of a
coordinate on which \(g\) vanishes will be replaced by a free set.

Write \([A]^p\) for the \(p\)-element subsets of a set \(A\), and
\(\powfin{A}\) for its finite subsets. In particular,
\([A]^0=\{\varnothing\}\). We use cardinals as initial ordinals.
Fix a set \(L\) of labels and a finite forbidden set \(T_v\) for each
\(v\in L\). These sets may contain points outside \(A\). For a well-ordered
set \(A\) and an abelian group \(V\), put
\begin{equation}\label{eq:rows}
 \CZ_A^p(V)=\prod_{s\in[A]^p}
 V^{(L_s)},\qquad L_s=\{v\in L:s\cap T_v=\varnothing\}.
\end{equation}
A row may use only finitely many labels. Different rows need not have
the same support. With \(s=\{a_0<\dots<a_{p}\}\) and \(v\in L_s\), put
\[
 (\delta z)_{s,v}=\sum_{j=0}^{p}(-1)^j z_{s\setminus\{a_j\},v}.
\]
This is well defined since \(L_s\subseteq L_t\) for \(t\subseteq s\).
The alternating sums give \(\delta^2=0\). The single row indexed by the empty set lies in degree zero.
A change of order gives an isomorphic complex by multiplying each row by
the sign of its reordering. Restrictions to subsets of \(A\) commute with
\(\delta\). An inadmissible entry is read as zero when a row is inserted
into a larger group of coordinates.

For a fixed \(b\in A\), retain only the labels \(v\) with
\(b\notin T_v\). The resulting subcomplex is contractible. For \(z\) of degree \(p\geq1\),
the homotopy is
\begin{equation}\label{eq:cone}
 (h_b z)_{t,v}=
 \begin{cases}
 (-1)^{|\{a\in t:a<b\}|}z_{t\cup\{b\},v},& b\notin t,\\
 0,&b\in t.
 \end{cases}
\end{equation}
It is zero on degree zero. In \(\delta h_b+h_b\delta\) the terms
deleting a vertex other than \(b\) cancel in pairs, leaving the identity.

\begin{lem}\label{lem:van}
For the complex \eqref{eq:rows} we have
\begin{align}
 H^p(\CZ_A^\bullet(V))&=0&&\text{if } |A|\geq\aleph_p,\label{eq:low}\\
 H^p(\CZ_A^\bullet(V))&=0&&\text{if }p\geq1,\ |A|<\aleph_{p-1}.
 \label{eq:high}
\end{align}
\end{lem}
\begin{proof}
Order \(A\) by the initial ordinal of its cardinality. For
\eqref{eq:low}, proceed by induction on \(p\). If \(p=0\), each
coordinate of a cocycle is zero by testing at a point outside its finite
forbidden set. Suppose \(p>0\) and let \(z\) be a \(p\)-cocycle. For any
proper initial segment \(B\) of size at least \(\aleph_{p-1}\), take
\[
 b\in A\setminus\left(B\ \cup\
 \bigcup_{s\in[B]^p}\ \bigcup_{v\in\supp z_s}T_v\right).
\]
The excluded set has size at most \(|B|<|A|\). The formula
\(u_{t,v}=(-1)^{p-1}z_{t\cup\{b\},v}\) for \(t\in[B]^{p-1}\)
gives \(\delta u=z|_B\). Indeed, evaluate \(\delta z\) on
\(s\cup\{b\}\) if \(b\notin T_v\). If \(b\in T_v\), both sides are zero.

Starting with the segment of length \(\aleph_{p-1}\), choose such
primitives compatibly. At a successor step the difference between the new
primitive restricted to the old segment and the old primitive is a
\((p-1)\)-cocycle. For \(p=1\) it vanishes. Otherwise it is a coboundary
by induction. Extend a primitive of the difference by zero on new rows
and subtract its coboundary. At a limit step take the union. Each row is
fixed once it appears, so its support stays finite. This proves \eqref{eq:low}.

We prove \eqref{eq:high} by induction on \(p\). The case \(p=1\) concerns finite \(A\). A cocycle
is constant in each label on \(A\setminus T_v\). These constants, taken
to be zero on empty domains, give a finitely supported primitive since
there are only finitely many rows. For \(p\geq2\), suppose a primitive has
been chosen on the segment \(B\) preceding \(b\). Extend it by zero to
\(B\cup\{b\}\) and subtract its coboundary from the given cocycle. The
remainder is supported on rows containing \(b\). Removing the last vertex
\(b\) identifies it with a \((p-1)\)-cocycle on \(B\) with label set
\(\{v:b\notin T_v\}\), since the omitted face contributes zero. Since
\(|B|<\aleph_{p-2}\), induction gives a primitive. Inserting \(b\) back
as the last vertex gives a correction supported on the new rows. Starting
with the empty segment and taking unions at limits finishes the proof.
\end{proof}

\begin{lem}\label{lem:diag}
If \(d\geq1\) and \(|A|\leq\aleph_{d-1}\), there are finite sets
\(T_v\subseteq A\setminus v\), \(v\in L=[A]^d\), and a cocycle
\(c\in\CZ_A^d(\ab)\) with \(c_{s,s}=1\) for all \(s\in[A]^d\).
\end{lem}
\begin{proof}
We may use the initial ordinal order. Indeed, after a change
of order, multiply each label \(v\) by the sign of the reordering
of \(v\) to restore the diagonal entries to one.
For \(d=1\) put \(T_{\{b\}}=\{a:a<b\}\).
These sets are finite. Give every admissible entry the value one. Each row
is finite, and each label is constant wherever it is defined.

Suppose \(d>1\) and that the assertion holds for \(d-1\).
Construct the data along the initial segments. When a new point \(b\) is
adjoined to \(B\), the old cocycle with labels \([B]^d\) has a primitive
by \eqref{eq:high}, since \(|B|<\aleph_{d-1}\). Extend the primitive by
zero and take its coboundary. This extends the old cocycle without changing
its old rows or forbidden sets. For the new labels use the induction
hypothesis on \(B\), of cardinality at most \(\aleph_{d-2}\). If \(c'\)
and \(T'_v\) are the data there, put
\[
 T_{v\cup\{b\}}=T'_v,\qquad
 c_{s\cup\{b\},v\cup\{b\}}=c'_{s,v}
 \quad(s,v\in[B]^{d-1})
\]
at admissible entries, and zero on old rows in the new labels.
For faces containing \(b\) the cocycle equation in a new label reduces
to that for \(c'\). Elsewhere it is zero. Each new row is the sum of two
finitely supported rows, and no later stage changes it. Taking unions
therefore gives the required cocycle.
\end{proof}

\begin{lem}\label{lem:free}
Let \(d\geq1\), \(|A|=\aleph_{d-1}\), \(L=[A]^d\), and \(T_v\cap v=\varnothing\).
For finitely many \(u_1,\ldots,u_h\in\CZ_A^{d-1}(V)\) there exists
\(s\in[A]^d\) with \((\delta u_j)_{s,s}=0\) for every \(j\).
\end{lem}
\begin{proof}
For \(t\in[A]^{d-1}\), let \(F(t)\) be the union of all labels \(v\) occurring
in row \(t\) of any \(u_j\). This is finite. The instance of Kuratowski's
free set theorem needed here \cite{GW} gives \(s\in[A]^d\) with
\(a\notin F(s\setminus\{a\})\) for every \(a\in s\).
Hence the label \(s\) is absent from every row indexed by a
codimension-one face of \(s\), as required.
\end{proof}

We can now prove the required strict stationarity. Notice that the
cardinality of \(I_q\) is immaterial.

\begin{prop}\label{prop:detection}
Let \(q\geq0\), \(m<\omega\), \(\ka=\aleph_m\) and \(d=m+1\). Suppose that
\begin{equation}\label{eq:range}
 |I_{q+1}|\leq\ka,\qquad
 H^i(P,D^{(\ka)})=0 \quad(q+1\leq i\leq q+d).
\end{equation}
For every finite \(S\subseteq I_q\) there is a finite \(T\subseteq I_{q+1}\)
such that
\begin{equation}\label{eq:detect}
 \{ f|_S : f:P_q\to D,\ (f\partial_{q+1})|_T=0\}
 = Z^q(P,D)|_S .
\end{equation}
No bound on the other bases is needed.
\end{prop}
\begin{proof}
Embed \(I_{q+1}\) in a set \(A\) of size \(\ka\). Take the data of
Lemma~\ref{lem:diag}, abbreviate \(\CZ_A^p(D)\) to \(C^p\), and let
\(L^d=\delta C^{d-1}\). The maps of the complex are \(R\)-linear.
By \eqref{eq:low} we have an exact sequence
\begin{equation}\label{eq:codim}
 0\longrightarrow C^0\longrightarrow C^1\longrightarrow\cdots
 \longrightarrow C^{d-1}\longrightarrow L^d\longrightarrow0.
\end{equation}
Each \(C^p\) is a product of direct summands of \(D^{(\ka)}\). Products
are exact in module categories and \(\Hom_R(P_i,-)\) commutes with them.
Thus \(H^i(P,C^p)=0\) in the range of \eqref{eq:range}. Splitting
\eqref{eq:codim} into short exact sequences and using that every \(P_i\)
is projective gives
\begin{equation}\label{eq:shift}
 H^{q+1}(P,L^d)=0.
\end{equation}
Indeed, the successive connecting maps inject this group into groups of
one higher degree, ending in \(H^{q+d}(P,C^0)=0\). For \(d=1\) one has
\(L^1\cong C^0\).

Suppose that no \(T\) works for a fixed \(S\). For each \(v\in[A]^d\)
choose a map \(f_v:P_q\to D\) with
\[
 (f_v\partial_{q+1})|_{T_v\cap I_{q+1}}=0,\qquad
 f_v|_S\notin Z^q(P,D)|_S .
\]
Define \(b:P_q\to C^d\) by \(b(x)_{s,v}=c_{s,v}f_v(x)\).
Every row is finite, and \(\delta b(x)=0\), since the map in the
label \(v\) is multiplication of the integral entries by \(f_v(x)\).
For a basis vector \(\alpha\in I_{q+1}\), only labels \(v\) with
\(\alpha\notin T_v\) occur in \(b\partial_{q+1}(\alpha)\).
Contracting at \(\alpha\) by \eqref{eq:cone} shows that this element
lies in \(L^d\). Hence \(b\partial_{q+1}\in Z^{q+1}(P,L^d)\).

By \eqref{eq:shift} there is \(a:P_q\to L^d\) with
\(a\partial_{q+1}=b\partial_{q+1}\). For \(x\in S\) write
\(a(x)=\delta u_x\). Lemma~\ref{lem:free} gives a single \(s\)
for which \(a(x)_{s,s}=0\) for all \(x\in S\). The map
\(x\mapsto (b(x)-a(x))_{s,s}\) is now a cocycle agreeing with \(f_s\)
on \(S\), since \(c_{s,s}=1\). This is a contradiction.
\end{proof}

\subsection{A test for one Tor group}
The link between finite relations and tensor products is the following
criterion of Emmanouil and
Talelli \cite[Proposition~1.5]{E11}, in the form given in
\cite[Proposition~1.2]{CE}.

For a divisible abelian group \(G\) put \(B^*=\Hom_{\ab}(B,G)\), with
\((\varphi r)(b)=\varphi(rb)\). Evaluation
\(\varphi\otimes x\mapsto (f\mapsto\varphi(f(x)))\) gives the comparison
\begin{equation}\label{eq:theta}
 \Phi_X^i:\Tor_i^R(B^*,X)\longrightarrow
 \Hom_{\ab}(\Ext_R^i(X,B),G)
 \qquad(i\geq0)
\end{equation}
by applying it to a projective resolution and using injectivity of \(G\).

\begin{criterion}[Emmanouil--Talelli]\label{prop:eval}
For any \(i\geq0\) the map \eqref{eq:theta} is injective for every
divisible \(G\) if and only if \(\Omega^i X\) is strictly \(B\)-stationary,
where \(\Omega^0 X=X\) and \(\Omega^iX\) denotes the \(i\)-th syzygy of \(X\).
\end{criterion}

\begin{thm}\label{thm:local}
Let \(q\geq1\), \(m<\omega\) and \(\ka=\aleph_m\).
Suppose \(X\) admits a free resolution \(P\) with
\(|I_{q+1}|\leq\ka\), and that
\[
 \Ext_R^q(X,D)=0,\qquad
 \Ext_R^{q+j}(X,D^{(\ka)})=0\quad(1\leq j\leq m+1).
\]
Then \(\Tor_q^R(\Hom_{\ab}(D,G),X)=0\) for all divisible \(G\).
In the case \(D=R\) one has \(\Tor_q^R(E,X)=0\) for every injective right
module \(E\).
\end{thm}
\begin{proof}
Proposition~\ref{prop:detection} is exactly \eqref{eq:str} for
\(\coker\partial_{q+1}=\Omega^q X\). Apply Criterion~\ref{prop:eval}
and use the zero target in \eqref{eq:theta}. In the last assertion
choose an additive embedding \(\iota:E\to G\) into a divisible group.
The map \(x\mapsto(r\mapsto\iota(xr))\) embeds \(E\) as a right
submodule of \(\Hom_{\ab}(R,G)\), and splits by injectivity.
\end{proof}

\begin{rem}\label{rem:image}
The size hypothesis in Theorem~\ref{thm:local} can equivalently be
imposed on a generating set of \(\im\partial_{q+1}\) in some free
resolution. Keep the resolution through \(P_q\), map a free module on
this generating set onto the kernel at \(P_q\), and complete arbitrarily.
No control of \(P_q\) or of the later syzygies is required.
\end{rem}

\section{Passing to the definable closure}\label{sec:definable}

Our next task is to solve the equation \(h\partial_q=f\) for a
cocycle \(f:P_q\to N\), where \(N\in\bD\). The first part of the next
lemma solves any finite subsystem. The second part, applied in degree
\(q-1\), allows us to change a solution without disturbing a prescribed
finite set of its values.

Fix \(m<\omega\), put \(\ka=\aleph_m\) and let \(t\geq1\) be an integer. Assume that
\begin{equation}\label{eq:hyp}
 |I_i|\leq\ka\quad(1\leq i\leq t+1),\qquad
 H^i(P,D^{(\ka)})=0\quad(1\leq i\leq t+m+1).
\end{equation}
For \(0\leq q\leq t\) and \(S\in\powfin{I_q}\), fix a witness
\(T(q,S)\) to \eqref{eq:detect}, taking \(T(q,\varnothing)=\varnothing\).

\begin{lem}\label{lem:finite}
Let \(N\in\bD\), \(0\leq q\leq t\), \(S\in\powfin{I_q}\), and
\(f:P_q\to N\) with \((f\partial_{q+1})|_{T(q,S)}=0\).
\begin{enumerate}
\item\label{it:solve} If \(q\geq1\), there exists \(h:P_{q-1}\to N\)
with \((h\partial_q)|_S=f|_S\).
\item\label{it:improve} For every finite \(U\subseteq I_{q+1}\)
there exists \(g:P_q\to N\) with \(g|_S=f|_S\) and
\((g\partial_{q+1})|_U=0\).
\end{enumerate}
\end{lem}
\begin{proof}
For \(N=D\), \(f|_S\) extends to a cocycle by Proposition~\ref{prop:detection}.
For \textup{(\ref{it:solve})} use also \(H^q(P,D)=0\), which holds because
\(D\) is a summand of \(D^{(\ka)}\). For \textup{(\ref{it:improve})} take the
extending cocycle itself.

For fixed \(q,S,U\) the hypothesis and the conclusions involve only
the coordinates in the indicated finite sets and in the supports of
their differentials. Other coordinates of a map out of a free module
can be chosen arbitrarily. Each assertion thus says that a finite
homogeneous linear system implies solvability of a second finite system
with the given parameters. These are implications between positive primitive formulas.
They pass from \(D\) to \(\bD\) by the description of definable
classes in \cite[Section~3.4]{Prest}.
\end{proof}

Having chosen the finite sets \(T(q,S)\), we replace \(P\) by its
truncation \(P'\) obtained by setting \(P'_i=0\) for \(i>t+1\) and keeping the remaining terms.
This does not change \(H^q(P,N)\) for \(q\leq t\). A \emph{coordinate}
subcomplex \(Q\) has \(Q_i\) spanned by \(J_i\subseteq I_i\), with
\(\supp\partial_i(x)\subseteq J_{i-1}\) for \(x\in J_i\). We call it
\emph{closed} if in addition
\[
 T(q,S)\subseteq J_{q+1}\qquad
 (0\leq q\leq t,\ S\in\powfin{J_q}).
\]
Write \(\|Q\|=|\coprod_i J_i|\). If \(\lambda\) is infinite, any
set of at most \(\lambda\) basis elements lies in a closed subcomplex
of size at most \(\lambda\). Indeed, adjoin the supports of all their
differentials and the sets \(T(q,S)\) for all their finite subsets in
each degree \(q\le t\), and repeat this procedure countably many
times. Unions of increasing chains of closed subcomplexes are closed.
Moreover, both assertions of Lemma~\ref{lem:finite} hold for a closed
subcomplex \(Q\). To see this, extend the given map by zero on the
remaining basis vectors and restrict the resulting solution to \(Q\).

\begin{lem}\label{lem:high}
Under \eqref{eq:hyp}, if \(Q\subseteq P'\) is closed and
\(\|Q\|\leq\aleph_j\), \(j<\omega\), then
\[
 H^q(Q,N)=0\qquad(j<q\leq t,\ N\in\bD).
\]
\end{lem}
\begin{proof}
For \(j=0\), take \(z\in Z^q(Q,N)\), \(1\leq q\leq t\).
Exhaust \(J_{q-1}\) and \(J_q\) by increasing sequences of finite sets
\(S_n,U_n\), respectively, enlarging \(U_n\) so that
\(T(q-1,S_n)\subseteq U_n\). By Lemma~\ref{lem:finite}\,\textup{(\ref{it:solve})}
we can solve \(h\partial_q=z\) on each \(U_n\). Given a solution \(h_n\)
there, take any solution \(h'\) on \(U_{n+1}\). The difference \(h_n-h'\)
kills \(\partial_q U_n\). Part~\textup{(\ref{it:improve})} in degree \(q-1\)
yields \(k\) agreeing with \(h_n-h'\) on \(S_n\) and killing
\(\partial_q U_{n+1}\). Then \(h_{n+1}=h'+k\) solves the next system
and agrees with \(h_n\) on \(S_n\). The eventual values on the basis
define a primitive of \(z\), since each differential has finite support.

For \(j>0\), express \(Q\) as the union of a continuous increasing chain
\((Q_\alpha)_{\alpha<\aleph_j}\) of closed subcomplexes of size at most
\(\aleph_{j-1}\), starting with zero. Enumerate the basis and use the
closure construction inside \(Q\) at each successor step. For \(q>j\)
the induction hypothesis gives vanishing in degrees \(q\) and \(q-1\)
on each stage. A primitive on \(Q_{\alpha+1}\) differs on \(Q_\alpha\)
from a prescribed one by a \((q-1)\)-cocycle. Write the difference as
a coboundary, extend its primitive by zero on the new basis elements,
and subtract the resulting coboundary. Take unions at limits. This
produces a primitive on all of \(Q\).
\end{proof}

\subsection{Restriction of cocycles}
The last lemma leaves the lowest \(j\) degrees undecided.
To deal with these degrees we use \v{S}\v{t}ov\'{\i}\v{c}ek's
result on continuous direct systems \cite[Proposition~5.2]{St}.
A club in an uncountable regular cardinal is a closed unbounded
subset, with closedness taken at limit ordinals below the cardinal.

\begin{lem}\label{lem:club}
Let \(P=\bigcup_{\alpha<\lambda}P_\alpha\) be a continuous increasing
union of coordinate subcomplexes, with \(P_0=0\) in the filtration
and \(\|P_\alpha\|<\lambda\), where \(\lambda\) is uncountable and
regular. Let \(N^{(\lambda)}\cong N\) and \(q\ge0\). If
\[
 H^{q+1}(P,N)=0=H^{q+1}(P_\alpha,N)\qquad(\alpha<\lambda),
\]
then \(Z^q(P,N)\to Z^q(P_\alpha,N)\) is onto for all \(\alpha\)
in a club.
\end{lem}
\begin{proof}
For any of these complexes \(U\) put \(B(U)=\coker(\partial^U_{q+1})\).
We have \(Z^q(U,C)=\Hom_R(B(U),C)\) and a natural injection
\[
        \Ext_R^1(B(U),C)\lhook\joinrel\longrightarrow H^{q+1}(U,C).
\]
Indeed, a map \(\im\partial^U_{q+1}\to C\) pulls back to a cocycle
on \(U_{q+1}\). This cocycle is a coboundary precisely when the
map extends to \(U_q\). No exactness of \(U\) is needed.

Take \(C\) to be any direct sum of copies of \(N\). Each cocycle
\(U_{q+1}\to C\) has image in a subsum of at most \(\lambda\)
copies, since the whole union has at most \(\lambda\) basis elements.
This subsum is a summand of \(N^{(\lambda)}\cong N\). Hence all
the displayed Ext groups vanish. The modules \(B(P_\alpha)\)
form a continuous direct system starting at zero, with colimit \(B(P)\),
and each is generated by fewer than \(\lambda\) elements.
Apply \cite[Proposition~5.2]{St} to this system and to the class of
all sums of copies of \(N\). On a club, every map to \(N\) extends
to each later member of the club. Successive extension along its
continuous enumeration gives a map on the colimit.
\end{proof}

\subsection{A finite range of degrees}
We now return to Theorem~\ref{intro:transfer}.
The two bounds in its statement have different purposes. To apply
Proposition~\ref{prop:detection} through degree \(t\) we need vanishing
through degree \(t+m+1\). For \(m>0\) the successive quotients in the proof
have bases of size at most \(\aleph_{m-1}\), so \(t\) must also suffice
for the induction hypothesis at \(\aleph_{m-1}\).

\begin{thm}\label{thm:finite}
Let \(r\geq1\), \(m<\omega\), \(\ka=\aleph_m\), and put
\[
 t_m=r+\binom{m+1}{2},\qquad b_m=r+\binom{m+2}{2}.
\]
Let \(P\) be a nonnegative complex of free modules. Suppose that
\begin{equation}\label{eq:finite}
 |I_i|\leq\ka\ (0\leq i\leq t_m+1),\qquad
 H^i(P,D^{(\ka)})=0\ (1\leq i\leq b_m).
\end{equation}
Then \(H^i(P,N)=0\) for \(1\leq i\leq r\) and every \(N\in\bD\).
\end{thm}
\begin{proof}
We argue by induction on \(m\), keeping \(r\) fixed. Put \(t=t_m\).
As \(b_m=t+m+1\), condition \eqref{eq:hyp} holds. Choose the finite
sets \(T(q,S)\) and form \(P'\) as above. For \(m=0\) the complex
\(P'\) is countably generated and \(t=r\). The assertion follows
from Lemma~\ref{lem:high} with \(Q=P'\).

Suppose that \(m\geq1\) and put \(W=D^{(\ka)}\in\bD\).
Well-order the union of the bases of \(P'\) in order type at most
\(\ka\). Starting with \(Q_0=0\), adjoin the next basis element at
each successor stage and take the closure described above. Take
unions at limit ordinals. We obtain a continuous chain with
\[
 P'=\bigcup_{\alpha<\ka}Q_\alpha,\qquad
 \|Q_\alpha\|\leq\aleph_{m-1}\quad(\alpha<\ka),
\]
since every ordinal less than \(\ka\) has cardinality at most
\(\aleph_{m-1}\). Lemma~\ref{lem:high} gives
\(H^i(Q_\alpha,W)=0\) for \(m\leq i\leq t\). In particular,
\(H^m(-,W)\) vanishes on \(P'\) and on all the \(Q_\alpha\).

Since \(W^{(\ka)}\cong W\), Lemma~\ref{lem:club} allows us to pass
to a continuous cofinal subchain on which every \((m-1)\)-cocycle with values in \(W\)
extends to \(P'\). If \(m>1\), such an extension is a coboundary
by \eqref{eq:finite}. Restricting it back to the given stage shows
that \(H^{m-1}(Q_\alpha,W)=0\) on the new chain. We can therefore
apply Lemma~\ref{lem:club} again, this time in degree \(m-2\).
We retain the zero stage at each step. Continuing down to degree
zero, we obtain a continuous cofinal chain, still denoted by
\((Q_\alpha)_{\alpha<\ka}\), such that
\begin{align*}
 H^i(Q_\alpha,W)&=0 &&(1\leq i\leq t),\\
 Z^0(P',W)&\longrightarrow Z^0(Q_\alpha,W)
 &&\text{is onto.}
\end{align*}
Put \(U_\alpha=Q_{\alpha+1}/Q_\alpha\). The short exact sequence
defining \(U_\alpha\) splits in each degree. Its cohomology sequence
contains the exact segment
\[
 H^{i-1}(Q_{\alpha+1},W)\longrightarrow H^{i-1}(Q_\alpha,W)
 \longrightarrow H^i(U_\alpha,W)
 \longrightarrow H^i(Q_{\alpha+1},W).
\]
For \(i=1\), the first map is onto since restriction from \(P'\)
factors through \(Q_{\alpha+1}\). For \(2\leq i\leq t\) the second
and fourth groups vanish. We have proved
\(H^i(U_\alpha,W)=0\) for \(1\leq i\leq t\).

Each term of \(U_\alpha\) is free on at most \(\aleph_{m-1}\)
generators, and \(D^{(\aleph_{m-1})}\) is a summand of \(W\).
Since \(t_m=b_{m-1}\), the induction hypothesis yields
\begin{equation}\label{eq:factors}
 H^i(U_\alpha,N)=0\qquad(1\leq i\leq r,\ N\in\bD).
\end{equation}
Fix \(N\in\bD\) and \(z\in Z^i(P',N)\), where \(1\le i\le r\).
Suppose that \(h_\alpha\partial_i=z|_{Q_{\alpha,i}}\).
Extend \(h_\alpha\) by zero on the new basis vectors to a map
\(\widetilde h:Q_{\alpha+1,i-1}\to N\). Then
\(z|_{Q_{\alpha+1,i}}-\widetilde h\partial_i\) induces a cocycle on
\(U_\alpha\). By \eqref{eq:factors} it is a coboundary there.
Adding the pullback of a primitive to \(\widetilde h\) gives
\(h_{\alpha+1}\) extending \(h_\alpha\). Starting with the zero map
and taking unions at limits, we get \(h\partial_i=z\) on \(P'\).
This proves the assertion.
\end{proof}

\begin{proof}[Proof of Theorem~\ref{intro:transfer}]
Apply Theorem~\ref{thm:finite} to a free resolution of \(M\) whose
terms all have rank at most \(\ka\). This gives the finite assertion
and hence the forward implication by varying \(r\). For the reverse
implication use \(D^{(\ka)}\in\bD\), since a definable class is closed
under finite sums and directed colimits.
\end{proof}

\subsection{Uniformity in the target}
A finite test chosen for \(D\) works throughout \(\bD\).

\begin{cor}\label{cor:uniform}
Under the equivalent conditions of Theorem~\ref{intro:transfer}, every syzygy of
\(M\) in a free resolution of the indicated size is strictly
\(\bD\)-stationary. The finite sets of relations in \eqref{eq:str}
can be chosen independently of \(B\in\bD\).
\end{cor}
\begin{proof}
In degree \(q\), use the presentation of
\(\Omega^q M=\coker\partial_{q+1}\) given by the resolution. Choose
\(T(q,S)\) for \(D\) as in Proposition~\ref{prop:detection}.
For \(B\in\bD\), we have \(B^{(\ka)}\in\bD\), so
\(\Ext_R^{>0}(M,B^{(\ka)})=0\) by Theorem~\ref{intro:transfer}. Proposition~\ref{prop:detection} thus gives a possibly different
test \(U\) for \(B\). Lemma~\ref{lem:finite}\,\textup{(\ref{it:improve})}, used
with this \(U\) and \(t\geq\max(1,q)\), shows that every tuple passing
the first test also passes the second. This proves uniformity.
\end{proof}

There is a similar uniformity for direct limits indexed by an
uncountable regular cardinal. In the next corollary, continuity means
that at every nonzero limit ordinal the given module is the direct
limit of the preceding modules. The transition maps need not be
monomorphisms.

\begin{cor}\label{cor:club}
Let \(0<m<\omega\), \(\ka=\aleph_m\), and suppose \(M,D\) satisfy
the equivalent conditions of Theorem~\ref{intro:transfer}. For any continuous
direct system \((X_\alpha)_{\alpha<\ka}\) of \(<\ka\)-presented modules
with colimit \(M\), there is a club of \(\alpha\) on which
\[
 \Hom_R(M,N)\longrightarrow\Hom_R(X_\alpha,N)
\]
is onto simultaneously for all \(N\in\bD\). In particular, the same
holds for restriction from any later stage.
\end{cor}
\begin{proof}
Use a free resolution and the chain in the proof of
Theorem~\ref{thm:finite} with \(r=1\). Put \(Y_\alpha=H_0(Q_\alpha)\).
These modules have fewer than \(\ka\) generators and relations, and
their continuous system has colimit \(M\), by exactness of directed
colimits. By \eqref{eq:factors} restriction on \(Z^0(-,N)\) between
successive stages is onto for every \(N\in\bD\). Extending step by
step and taking unions gives the assertion for all \(Y_\alpha\).

We compare the two direct systems without assuming
monic transition maps. A map from a \(<\ka\)-presented module into either
colimit factors through a stage. Lift its generators and then pass to a
common upper bound killing the fewer than \(\ka\) relations. Likewise
two such maps into stages agreeing in the colimit agree at a later stage,
by checking generators. Choose factorizations
\(a_\alpha:X_\alpha\to Y_{u(\alpha)}\) and
\(b_\alpha:Y_\alpha\to X_{v(\alpha)}\) of the structure maps, with
\(u(\alpha),v(\alpha)\geq\alpha\). For each pair \(\alpha<\beta\)
choose bounds witnessing the compatibility of \(a_\alpha,a_\beta\)
and of \(b_\alpha,b_\beta\) with the transition maps at later stages.
Also choose bounds at which \(b_{u(\alpha)}a_\alpha\) and
\(a_{v(\alpha)}b_\alpha\) agree with the corresponding transition maps.
At every limit ordinal \(\gamma\) closed under all these bounds and
\(u,v\), continuity gives inverse isomorphisms
\(X_\gamma\rightleftarrows Y_\gamma\) over \(M\). These ordinals form
the required club.
\end{proof}

We conclude the argument by allowing a class of coefficients. Even
when the class is proper, only a set of its members is needed for a
fixed complex \(P\).

\begin{thm}\label{thm:class}
Let \(\mathcal D\) be a class of left modules. Retain the size conditions
on \(P\) in Theorem~\ref{thm:finite} and replace its vanishing condition by
\[
 H^i\left(P,\bigoplus_{\xi<\mu}D_\xi\right)=0
 \qquad(1\leq i\leq b_m,\ \mu\leq\ka,\ D_\xi\in\mathcal D).
\]
Then \(H^i(P,N)=0\) for \(1\leq i\leq r\) and all
\(N\in\Def(\mathcal D)\). Consequently for a strongly
\(\ka\)-presented module \(M\) the following are equivalent.
\begin{enumerate}
\item \(M\in{}^\perp\Def(\mathcal D)\).
\item \(\Ext_R^i(M,\bigoplus_{\xi<\mu}D_\xi)=0\) whenever \(i\geq1\),
\(\mu\leq\ka\) and \(D_\xi\in\mathcal D\) for every \(\xi<\mu\).
\end{enumerate}
Repetitions are allowed.
\end{thm}
\begin{proof}
Let \(R_0\) be the unital subring generated by the matrix entries of
\(\partial_i\) for \(1\leq i\leq t_m+1\). Since the columns are
finite and the indicated bases have size at most \(\ka\), one has
\(|R_0|\leq\ka\). Consider all implications in finitely many variables
of the following form, with matrices over \(R_0\).
\[
 Ax=0\quad\Longrightarrow\quad
 \text{there exists }y\text{ such that }Bx+Cy=0 .
\]
Here \(x,y\) are columns of module elements. There are at most \(\ka\)
such implications. For each one failing somewhere in \(\mathcal D\),
choose a member on which it fails, and let \(D\) be the direct sum of
the chosen modules, with empty sum zero. An implication holding in
\(D\) holds in each summand, by projection of solutions, hence throughout
\(\mathcal D\) by the choice of witnesses. As in Lemma~\ref{lem:finite}
it then holds on \(\Def(\mathcal D)\).

By hypothesis \(H^i(P,D^{(\ka)})=0\) through \(b_m\), since the sum
still has at most \(\ka\) terms. To see why the argument of
Theorem~\ref{thm:finite} applies to \(N\in\Def(\mathcal D)\), observe
that its proof uses only the displayed implications over \(R_0\)
which hold in \(D\). Indeed, the countable step uses only
the two implications of Lemma~\ref{lem:finite}. Tuple agreement and
the required differential equations are of the displayed form.
At a higher step the chain giving \eqref{eq:factors} is chosen using
\(D^{(\ka)}\) alone, before considering \(N\). The quotient differentials
are submatrices of the original ones, with the induced bases. Hence
their coefficients still lie in \(R_0\), and the same assertion for
each quotient follows by induction on \(m\). Gluing primitives imposes
no further condition on \(N\). This proves the finite statement.
For (ii) \(\Rightarrow\) (i), apply the finite statement for all \(r\)
to a free resolution of \(M\) of rank at most \(\ka\) in each degree.
For (i) \(\Rightarrow\) (ii), use closure under direct sums.
\end{proof}

\section{Gorenstein projectives and the size of a resolution}\label{sec:gp}

For a totally acyclic complex of free modules there is a way to
apply Theorem~\ref{thm:local} one degree at a time. Its advantage is
that \(\aleph_\omega\) has countable cofinality. A countable list
of smaller cardinals need not have a common bound below
\(\aleph_\omega\).

We use two results of \v{S}aroch and \v{S}\v{t}ov\'{\i}\v{c}ek
\cite[Theorems~4.4 and~4.9]{SS}. Over any ring,
\[
     \PGF(R)\subseteq{}^\perp\overline R,
     \qquad(\PGF(R),\PGF(R)^\perp)
          \text{ is a complete hereditary cotorsion pair}.
\]
In particular, PGF modules are closed under summands and transfinite
extensions. We also use that Gorenstein projectives form a resolving
class closed under direct summands \cite[Theorem~2.5]{Holm}.

\begin{prop}\label{prop:smallcomplete}
Let \(P\) be a totally acyclic complex of free modules such that each
term has rank less than \(\aleph_\omega\). Then \(J\tn_R P\) and
\(\Hom_R(P,N)\) are acyclic for every injective right module \(J\)
and every \(N\in\overline R\).
\end{prop}
\begin{proof}
For \(X=\coker(\partial_{i+1}:P_{i+1}\to P_i)\), take the resolution
ending in \(P_i\to X\). All its positive Ext groups against projectives
vanish. Choose \(m\) such that \(P_{i+2}\) has rank at most
\(\aleph_m\). Theorem~\ref{thm:local}, with \(q=1\) and \(D=R\),
gives \(\Tor_1^R(J,X)=0\). Varying \(i\) proves tensor exactness.
Every cycle is therefore PGF, and the cited orthogonality gives
exactness of \(\Hom_R(P,N)\) by the short exact sequences of cycles.
\end{proof}

\begin{proof}[Proof of Theorem~\ref{intro:gp}]
Write \(Q_i\), \(i\ge0\), for the terms of the given resolution.
For each \(i\) choose an infinite \(\lambda_i<\aleph_\omega\)
with \(Q_i\) generated by at most \(\lambda_i\) elements. Add the
contractible complex \(R^{(\lambda_i)}\xrightarrow{1}R^{(\lambda_i)}\)
in degrees \(i+1,i\) for every \(i\). The resulting resolution is
free, since \(Q_i\oplus R^{(\lambda_i)}\cong R^{(\lambda_i)}\).
Each degree involves at most two of the added complexes.

For the other half of a complete resolution, fix an infinite
\(\lambda<\aleph_\omega\) bounding the number of generators of \(M\).
Following \cite{DZ}, embed \(M\) in a free module \(L\)
with Gorenstein projective cokernel, using a projective complement
if necessary. The images of the chosen generators lie in a coordinate
summand \(F\) of rank at most \(\lambda\). Since \(F/M\) is a summand
of \(L/M\), it is again Gorenstein projective and \(\lambda\)-generated.
Iteration gives a free coresolution of \(M\) with this bound.
Splice the two halves at \(M\). All cycles are Gorenstein projective,
so the resulting complex is totally acyclic. Now apply
Proposition~\ref{prop:smallcomplete}. If \(R\) is left Noetherian,
every submodule of a free module of infinite rank \(\lambda\) is
\(\lambda\)-generated, by restriction to its finite coordinate summands.
This gives the last assertion.

With a uniform bound \(\lambda=\aleph_m\), the same construction
respects that bound in every degree. In this case exactness against
\(\overline R\) also follows directly from Theorem~\ref{intro:transfer}
applied to the cycles.
\end{proof}

\subsection{Cardinal coherence}
For an infinite cardinal \(\ka\), we call \(R\) \emph{left
\(\ka\)-coherent} if every \(\ka\)-generated left ideal is
\(\ka\)-presented. An ordinary left coherent ring has this property
for every infinite \(\ka\), by taking the union of the relation
modules on the finite subsets of a generating set.

\begin{lem}\label{lem:kernel}
Suppose that \(R\) is left \(\ka\)-coherent, where \(\ka\) is
infinite. Let \(\lambda\geq\ka\) be a cardinal. If \(u:F\to L\)
is a homomorphism of free modules and \(F\) has rank at most
\(\lambda\), then \(\ker u\) is \(\lambda\)-generated. Consequently,
\(R\) is left \(\lambda\)-coherent, and every \(\lambda\)-presented
module and every \(\lambda\)-generated submodule of a projective
module is strongly \(\lambda\)-presented.
\end{lem}
\begin{proof}
First take \(\lambda=\ka\) and \(L=R\). The image of \(u\) is
\(\ka\)-presented, so Schanuel's lemma gives the assertion for
\(\ker u\). For \(L=R^n\) proceed by induction on \(n\).
Let \(K\) be the kernel of the first coordinate of \(u\), and take
an epimorphism \(F'\to K\) with \(F'\) free of rank at most \(\ka\).
The kernel of the composite \(F'\to K\to R^{n-1}\), formed with the
remaining coordinates, maps onto \(\ker u\). This proves the finite
rank case.

For arbitrary \(F,L\), restrict \(u\) to the span of each finite
subset of the basis of \(F\). Its image lies in a finite rank
coordinate summand of \(L\). There are at most \(\lambda\) such
subsets, and each restricted kernel is generated by at most \(\ka\)
elements. Their union is \(\ker u\). Applying this first to a map
into \(R\) proves left \(\lambda\)-coherence. Repeated application
to the successive kernels of a presentation proves the assertion
about resolutions. For a submodule of a projective, embed the
projective in a free module and start with a free epimorphism onto
the submodule.
\end{proof}

\begin{cor}\label{cor:strong}
Let \(m<\omega\) and \(\ka=\aleph_m\).
\begin{enumerate}
\item Every \(\ka\)-generated strongly Gorenstein projective module
is a PGF module.
\item If \(R\) is left \(\ka\)-coherent, every \(\ka\)-generated
Gorenstein projective module is a PGF module.
\end{enumerate}
\end{cor}
\begin{proof}
For (i), let \(0\to M\to Q\to M\to0\) be the short exact sequence
coming from a periodic complete projective resolution. Generators
of the submodule together with lifts of generators of the quotient
generate \(Q\). Repeating this sequence shows that \(M\) is strongly
\(\ka\)-presented. Apply Theorem~\ref{intro:gp}.
For (ii), embed the given module in a projective module and use
Lemma~\ref{lem:kernel} followed by Theorem~\ref{intro:gp}.
\end{proof}

\begin{rem}\label{rem:invariants}
Write \(\silp R\) for the supremum of the injective dimensions
of projective left modules and \(\spli R\) for the supremum of
the projective dimensions of injective left modules.
For a commutative \(\aleph_m\)-coherent ring, \(m<\omega\), one gets
\(\silp R=\spli R\). More generally, under left \(\aleph_m\)-coherence,
\[
        \silp R+\silp R^{\op}=\spli R+\spli R^{\op}.
\]
Indeed, if \(n=\silp R<\infty\), apply Theorem~\ref{thm:local} to
\(R/J\) in degree \(n+1\), with \(D=R\), for each finitely generated
left ideal \(J\). Lemma~\ref{lem:kernel} gives the required resolution.
The ideal criterion for flatness gives \(\sfli R^{\op}\le n\),
where \(\sfli\) measures the flat dimensions of injectives.
If also \(\silp R^{\op}<\infty\), the inequality
\(\FPD R^{\op}\le\silp R^{\op}\) for the big finitistic projective
dimension and \cite[Theorem~1.18]{CELTW} show that \(R^{\op}\)
is left Gorenstein regular. Thus \(R^{\op}\) is right weakly
coherent and \(\spli R\le\silp R+\silp R^{\op}<\infty\)
by \cite[Remark~1.4(ii) and Proposition~3.1]{CE}.
Whenever both \(\spli\)'s are finite,
\cite[Proposition~23]{DE} gives equality on each side. This also
settles the case of infinite sums. Compare \cite{DZ}.
\end{rem}

\subsection{Filtrations of PGF modules}
A filtration of \(M\) is a continuous chain
\(0=M_0\subseteq M_1\subseteq\cdots\subseteq M_\tau=M\)
with factors \(M_{\alpha+1}/M_\alpha\) for \(\alpha<\tau\).
For \(\aleph_0\)-coherent rings see \cite[Theorem~4.9 and the
discussion after Example~4.10]{SS}. For the higher cardinals we
use a criterion that can be checked on finite submatrices.

\begin{lem}\label{lem:tensor}
Let \(P\) be an exact complex of free modules with bases \(I_q\),
\(q\in\ab\). Then \(E\otimes_R P\) is exact for every injective right
module \(E\) if and only if for each \(q\) and each finite
\(S\subseteq I_q\) there is a finite \(T\subseteq I_{q+1}\) such that
\begin{equation}\label{eq:matrix}
 f:P_q\to R,\quad (f\partial_{q+1})|_T=0
 \quad\Longrightarrow\quad
 f|_S=(h\partial_q)|_S\quad\text{for some }h:P_{q-1}\to R .
\end{equation}
\end{lem}
\begin{proof}
Suppose first that tensor exactness holds. Write
\(X_q=\coker\partial_{q+1}\), so \(X_q\) is a first syzygy of
\(X_{q-1}\). The \(X_q\) are in \(\PGF\), and
\(\Tor_1^R(E,X_{q-1})=0\) for every injective right \(E\), as computed
by the tail of \(P\). Take \(E=\Hom_{\ab}(R,G)\), injective by
adjunction when \(G\) is divisible. Criterion~\ref{prop:eval} makes
\(X_q\) strictly \(R\)-stationary. Hence \(f|_S\) for a map in
\eqref{eq:matrix} agrees with the restriction of a cocycle. This cocycle
is a coboundary because \(\Ext_R^1(X_{q-1},R)=0\).

For the converse we do not need exactness of \(P\) itself.
Take a cycle \(z=\sum_{s\in S}z_s\otimes e_s\) in
\(E\otimes_R P_q\) with \(E\) injective. The right linear map
\[
 \Hom_R(P_q,R)\longrightarrow E,\qquad
 f\longmapsto\sum_{s\in S}z_s f(e_s)
\]
vanishes on maps \(h\partial_q\) by the cycle equation. By
\eqref{eq:matrix} it vanishes on the kernel of
\(f\mapsto(f\partial_{q+1})|_T\). Thus it factors through the image in
the finite free right module \(R^T\). Extend this factor to \(R^T\)
by injectivity, and denote the values on its basis by \(w_t\).
For every \(f:P_q\to R\) this gives
\[
 \sum_{s\in S}z_s f(e_s)=\sum_{t\in T}w_t f(\partial_{q+1}e_t).
\]
Taking \(f\) successively equal to the basis projections shows that
\(z=(1\otimes\partial_{q+1})(\sum_{t\in T}w_t\otimes e_t)\).
Thus every cycle is a boundary.
\end{proof}

\begin{thm}\label{thm:filtration}
Let \(R\) be left \(\ka\)-coherent, where \(\ka=\aleph_m\) and
\(m<\omega\). For any module \(M\) the following conditions are
equivalent.
\begin{enumerate}
\item \(M\) is a PGF module.
\item \(M\) has a filtration by \(\ka\)-generated PGF modules.
\item \(M\) has a filtration by \(\ka\)-generated Gorenstein
projective modules.
\item \(M\) has a filtration by Gorenstein projective modules each
generated by fewer than \(\aleph_\omega\) elements.
\end{enumerate}
\end{thm}
\begin{proof}
(i) \(\Rightarrow\) (ii). Write \(M=Z_0(L)\) for an exact complex
\(L\) of projectives such that \(E\otimes_R L\) is exact for every
injective right module \(E\). Adding contractible complexes of the
form \(0\to R^{(\mu)}\xrightarrow{1}R^{(\mu)}\to0\) in all adjacent
degrees, with \(\mu\) sufficiently large, gives a complex \(P\) of
free modules. Denote by \(p:P\to P\) the idempotent with image \(L\).
We shall construct a filtration of \(P\) by subcomplexes invariant
under \(p\). This will give a filtration of \(M\) itself.

Choose a finite set \(T(q,S)\) as in Lemma~\ref{lem:tensor} for each
\(q\in\ab\) and each finite \(S\subseteq I_q\). Start with at most
\(\ka\) basis elements in all degrees together. For each selected
basis element adjoin the supports of its images under \(\partial\)
and \(p\). Also adjoin \(T(q,S)\) for every finite set \(S\) of
selected basis elements of degree \(q\). Finally, if \(F_q\) is the
span of the current selection in degree \(q\), choose at most \(\ka\)
generators for \(\ker(\partial_q|_{F_q})\) by Lemma~\ref{lem:kernel}.
Lift each of them to \(P_{q+1}\) and adjoin the supports of the lifts.

Repeat these operations countably many times. The resulting coordinate
subcomplex \(Q\) is invariant under \(p\) and has at most \(\ka\)
basis elements. Each cycle of \(Q\) belongs to one of the restricted
kernels considered in the construction, so \(Q\) is exact.
Condition \eqref{eq:matrix} holds in \(Q\), since we may extend a
map by zero to \(P_q\) and restrict the solution to \(Q_{q-1}\).
Thus \(E\otimes_R Q\) is exact. The sequence
\(0\to Q\to P\to P/Q\to0\) splits in each degree, whence \(P/Q\)
is exact both before and after tensoring with \(E\).

Well-order the basis of \(P\). At each successor step apply the same
construction in the quotient by the preceding subcomplex, with the
induced idempotent and with finite sets chosen in that quotient.
Include the next basis vector and take the inverse image of the
resulting subcomplex. At a limit ordinal take the union. Exactness
before and after tensoring is preserved at limits by exactness of
direct limits, and the quotient again has both properties. We obtain
a continuous filtration \((P^\alpha)\) of \(P\).

Write \(U^\alpha=P^{\alpha+1}/P^\alpha\) and let \(\bar p\) be the
induced idempotent. Taking images of the idempotents gives an exact
sequence of complexes
\[
 0\longrightarrow pP^\alpha\longrightarrow pP^{\alpha+1}
 \longrightarrow \bar p U^\alpha\longrightarrow0 .
\]
Each complex is a direct summand of one which is exact before and
after tensoring with \(E\). Since \(H_{-1}(pP^\alpha)=0\), taking cycles gives
\[
 Z_0(pP^{\alpha+1})/Z_0(pP^\alpha)\cong Z_0(\bar p U^\alpha).
\]
The latter is a PGF module generated by at most \(\ka\) elements,
being an image of \((\bar p U^\alpha)_1\). The modules \(Z_0(pP^\alpha)\)
therefore give the required filtration of \(M\).

The implications (ii) \(\Rightarrow\) (iii) \(\Rightarrow\) (iv)
are immediate. For (iv) \(\Rightarrow\) (i), each factor is
\(\aleph_j\)-generated for some finite \(j\geq m\), which may vary
with the factor. By Lemma~\ref{lem:kernel} and
Corollary~\ref{cor:strong}(ii), each factor belongs to \(\PGF\).
The assertion follows since \(\PGF\) is closed under transfinite
extensions.
\end{proof}

\begin{ex}
Let \(B=k[x]/(x^2)\) for a field \(k\). The periodic complex with
differential \(x\) shows that \(k\) is Gorenstein projective.
For any set \(I\), well-ordering \(I\) gives a filtration of
\(k^{(I)}\) with factors \(k\). Thus \(k^{(I)}\) is PGF even when
\(|I|\geq\aleph_\omega\). It is not flat for \(I\ne\varnothing\),
since \(\Tor_1^B(k,k^{(I)})\cong k^{(I)}\).
\end{ex}

For a left Noetherian ring we can now express the equality
\(\GP=\PGF\) in terms of filtrations. We include a related
criterion in terms of right Ext orthogonals, as in \cite{DZ}.
Write \(\mathcal X^\perp\) for the modules \(N\) with
\(\Ext_R^i(X,N)=0\) for all \(i>0\) and all \(X\in\mathcal X\).

\begin{cor}\label{cor:union}
Over a left Noetherian ring, \(\GP=\PGF\) if and only if every
Gorenstein projective module has a filtration by countably generated
Gorenstein projective modules. Over any ring,
\[
 \PGF^\perp=\GP^\perp\cup\GF^\perp
 \quad\Longleftrightarrow\quad
 \GP=\PGF\ \text{or}\ R\text{ is left perfect}.
\]
\end{cor}
\begin{proof}
The first assertion is Theorem~\ref{thm:filtration} with \(m=0\).
For the second, suppose that the union equals \(\PGF^\perp\).
If the two classes in the union were incomparable, we could choose
one module in each difference. Their sum would belong to neither class,
since both are closed under summands. This contradicts closure of
\(\PGF^\perp\) under finite sums. Thus \(\PGF^\perp\) equals
one of the two classes.

If it equals \(\GP^\perp\), the cotorsion pair in \cite[Theorem~4.9]{SS}
gives \(\GP\subseteq{}^\perp(\PGF^\perp)=\PGF\). In the other
case the same argument gives \(\GF\subseteq\PGF\). Every flat
module is then PGF and hence projective by \cite[Theorem~4.4]{SS},
so \(R\) is left perfect. Conversely, over a left perfect ring the
defining complexes for \(\GF\) and \(\PGF\) coincide. Either
equality of classes gives the stated union since
\(\PGF\subseteq\GP\cap\GF\).
\end{proof}

We next prove that every Gorenstein projective over a Noetherian
PI ring admits the filtration in Corollary~\ref{cor:union}.
The argument will give the stronger assertion of Theorem~\ref{thm:A}
for complexes.

\section{Testing a complex in a category of functors}\label{sec:functors}

In this section and the next two, complexes are indexed
cohomologically, with \(C[1]^i=C^{i+1}\). We want to vary the target
of \(\Hom_R(P,-)\) while keeping the source fixed. For flat targets
this can be done in a category where every finitely generated right
module \(U\) gives an object, and any left action on \(U\) induces a
right action on that object.

Fix a right Noetherian ring \(R\). Take a small skeleton of the category
\(\mods R\) of finitely generated right modules. We use the locally
coherent Grothendieck category
\[
 \A=\Ind((\mods R)^{\op})
      \simeq \Lex(\mods R,\Ab).
\]
The functors on the right are additive, covariant and left exact.
The exact embedding of \((\mods R)^{\op}\) into \(\A\) sends \(U\)
to \(h^U=\Hom_{R^{\op}}(U,-)\). These objects are the finitely
presented objects of \(\A\) and form a family of generators. Filtered
colimits are computed pointwise. We use the standard description of
the ind-completion of a small abelian category
\cite[Chapter~11]{Krause}.

For a flat left \(R\)-module \(F\) put \(\til F=-\tn_R F\) on \(\mods R\).
In particular \(\til R=h^R\). In this category an epimorphism need
not be surjective at every module. We will only use pointwise exactness
when it follows from the properties of the objects in question.

\begin{lem}\label{lem:ext}
For \(M,U\in\mods R\) and \(q\ge 0\) there are natural isomorphisms
\[
 \Ext^q_{\A}(h^M,h^U)\cong \Ext^q_{R^{\op}}(U,M).
\]
For any flat left \(R\)-module \(F\) and \(q>0\) one has
\(\Ext^q_{\A}(h^M,\til F)=0\).
\end{lem}

\begin{proof}
In a locally coherent Grothendieck category, Ext between finitely
presented objects can be computed in the abelian subcategory of
finitely presented objects. Moreover, with the first variable
finitely presented, Ext commutes with filtered colimits in the second
variable \cite[Lemma~8.3 and its proof]{PS}. The first assertion
therefore follows from \(\A_{\mathrm{fp}}\simeq(\mods R)^{\op}\).
For the second, write \(F\) as a filtered colimit of finite free
modules \cite{Laz} and use \(\Ext^q_{R^{\op}}(R^n,M)=0\) for \(q>0\).
\end{proof}

\begin{lem}\label{lem:compare}
Let \(P\) be any complex of projective left \(R\)-modules and let
\(X=\til P\) denote its termwise image. For every flat left module
\(F\) and every integer \(n\) there is an isomorphism
\begin{equation}\label{eq:compare}
 \Hom_{\D(\A)}(X,\til F[n])
       \cong \coh^n\Hom_R(P,F).
\end{equation}
\end{lem}

\begin{proof}
Every exact functor \(Y\) on \(\mods R\) is naturally isomorphic to
\(-\tn_R Y(R)\). The isomorphism follows first on finite free modules
and then from a finite presentation. The module \(Y(R)\) is flat by
the criterion using finitely generated right ideals. This argument
also identifies natural transformations between such functors with
homomorphisms of their values at \(R\).

By Yoneda and the exactness of \(h^{(-)}\), every injective object of
\(\A\) is an exact functor. More generally, the vanishing of
\(\Ext^1_{\A}(h^M,Y)\) for all \(M\) implies exactness of \(Y\)
by applying \(\Hom_{\A}(-,Y)\) to the images of short exact
sequences in \(\mods R\).

Choose an injective resolution \(\til F\to I^\bullet\) in \(\A\).
By Lemma~\ref{lem:ext} and dimension shifting, all its cosyzygies are
exact functors. The short exact sequences defining them are pointwise
exact, as one sees by applying \(\Hom_{\A}(h^M,-)\). On evaluating at
\(R\) we obtain a map \(F\to I^\bullet(R)\) whose cone is an acyclic
complex of flat modules with flat cycles. By Neeman's theorem
\cite[Theorem~8.6]{Neeman} this cone is right orthogonal to every
complex of projectives in the homotopy category of flat modules.
It follows that
\[
 \Hom_R(P,F)\longrightarrow \Hom_R(P,I^\bullet(R))
           \cong \Hom_{\A}(X,I^\bullet)
\]
is a quasi-isomorphism. The bounded below complex \(I^\bullet\) of
injectives computes the derived Hom, even for unbounded \(X\).
\end{proof}

Fix \(P\) and \(X\) as in the lemma, and write
\[
 \W=\{Y\in\D(\A)\mid
       \Hom_{\D(\A)}(X,Y[n])=0\text{ for all }n\in\Z\}.
\]
This is a triangulated subcategory closed under direct summands and
products in the derived category. In particular it is closed under
homotopy inverse limits of towers, defined by the triangle
\[
 \holim_r Y_r\longrightarrow \dprod_r Y_r
       \xrightarrow{1-\mathrm{shift}} \dprod_r Y_r
       \longrightarrow (\holim_r Y_r)[1].
\]
Here the shift takes the component of index \(r+1\) to the component
of index \(r\) by the transition map.

We use the fact that a short exact sequence of towers of complexes
with a common lower bound induces a triangle of homotopy inverse
limits. To check this, resolve in the Grothendieck category of towers
by bounded below complexes of injectives. Evaluation at level \(r\)
preserves injectives, since its left adjoint puts a copy of an object
at every level \(s\leq r\), with identity transitions, and zero above
\(r\). Thus the ordinary product on these resolutions computes the
derived product. The shifted cone of \(1-\mathrm{shift}\) on this
product defines a triangulated functor on the homotopy category of
the resolutions. Indeed it is the total complex of a two-column
diagram of additive functors and commutes with mapping cones up to
the usual change of sign. This also shows that a constant tower with
identity transitions has homotopy inverse limit its constant value,
by the split exact product sequence on a fixed injective resolution.

\begin{lem}\label{lem:orth}
\leavevmode
\begin{enumerate}
\item[\rm (i)] A bounded below complex whose terms, placed in degree zero,
belong to \(\W\) belongs to \(\W\).
\item[\rm (ii)] If \(\Hom_R(P,R^{(\N)})\) is acyclic, then
\((h^U)^{(\N)}\in\W\) for every \(U\in\mods R\).
\end{enumerate}
\end{lem}

\begin{proof}
For (i) take the inverse tower of brutal upper truncations, with
projection maps. Each truncation belongs to \(\W\) by finite extensions.
The complex is their homotopy inverse limit. Indeed the kernels
of the projections from the given complex to the truncations have
lower bounds tending to \(+\infty\). Their homotopy inverse limit is
zero, since a product in \(\D(\A)\) of objects in \(\D^{\geq b}(\A)\)
is again in \(\D^{\geq b}(\A)\), and one may discard finitely many
terms of a tower. The product assertion follows by taking injective
resolutions with a common lower bound. Applying the preceding
observation to the kernel tower, the constant tower and the tower
of truncations gives (i).

For (ii), \((h^R)^{(\N)}\in\W\) by Lemma~\ref{lem:compare}.
Take a resolution of \(U\) by finite free right modules. Applying
\(h^{(-)}\) and taking countably many copies gives a resolution
\[
 0\longrightarrow (h^U)^{(\N)}
 \longrightarrow (h^{Q_0})^{(\N)}
 \longrightarrow (h^{Q_1})^{(\N)}
 \longrightarrow\cdots .
\]
Coproducts are exact in \(\A\). Each term after the first is a direct
summand of \((h^R)^{(\N)}\), so (i) applies.
\end{proof}

\subsection{Objects with an auxiliary ring action}

Let \(S\) be a ring. A right \(S\)-object \(Y\) of \(\A\) is an object
equipped with a homomorphism \(S^{\op}\to\End_{\A}(Y)\).
For a left \(S\)-module \(F\) the tensor \(Y\tn_S F\) is defined by
taking a free presentation of \(F\) and the corresponding cokernel
of a map of coproducts of \(Y\). This construction preserves colimits
in \(F\). In particular it takes pure exact sequences of modules to
exact sequences in \(\A\), since these are filtered colimits of split
exact sequences \cite{Prest}. For flat \(F\) the functor
\(-\tn_S F\) on right \(S\)-objects is exact, by the description
of flat modules as filtered colimits of finite free modules.

Write
\[
        E^q_M(Y)=\Ext^q_{\A}(h^M,Y).
\]
These groups carry right \(S\)-actions. For every flat left \(S\)-module
\(F\), the same filtered colimit argument as in Lemma~\ref{lem:ext}
gives a natural isomorphism
\begin{equation}\label{eq:basechange}
       E^q_M(Y\tn_S F)\cong E^q_M(Y)\tn_S F .
\end{equation}

\begin{lem}[Products]\label{lem:products}
Suppose \(S\) is right Noetherian and \(E^q_M(Y)\) is finitely
generated over \(S\) for every \(M\in\mods R\) and \(q\geq0\).
For any family \((F_i)_{i\in I}\) of flat left \(S\)-modules,
the comparison map
\begin{equation}\label{eq:prod}
 Y\tn_S\prod_{i\in I}F_i
       \longrightarrow \dprod_{i\in I}(Y\tn_S F_i)
\end{equation}
is an isomorphism in \(\D(\A)\). The same holds for a family of
complexes of flat modules supported in a common finite interval.
Here the right side denotes the product in the derived category.
\end{lem}

\begin{proof}
The product of the \(F_i\) is flat by Chase's theorem \cite{Chase}.
Apply \(\Hom_{\D(\A)}(h^M,-[q])\) to \eqref{eq:prod}. On the left
use \eqref{eq:basechange}, and on the right use the universal property
of the product. The resulting map for \(q\geq0\) is
\[
    E^q_M(Y)\tn_S\prod_i F_i\longrightarrow
                 \prod_i\bigl(E^q_M(Y)\tn_S F_i\bigr),
\]
an isomorphism since \(E^q_M(Y)\) is finitely presented.
For \(q<0\) both sides vanish. These tests detect isomorphisms between
bounded below complexes. Indeed, if the first nonzero cohomology of
a cone is in degree \(r\), some \(h^M\) maps nontrivially to that
cohomology object, hence to the cone shifted by \(r\), by truncation.
The assertion for finite intervals follows by filtering the complexes
by their terms. Products of triangles are triangles, as can also be
seen here using bounded below injective resolutions.
\end{proof}

We record a duality argument that will be used with two different
coefficient rings.

\begin{lem}[Passing to flat modules]\label{lem:pass}
Let \(S\) be right Noetherian and \(Y\) a right \(S\)-object of \(\A\).
If \(Y\tn_S J^+\in\W\) for every injective right \(S\)-module \(J\),
then \(Y\tn_S F\in\W\) for every flat left \(S\)-module \(F\).
Under the hypotheses of Lemma~\ref{lem:products} it suffices to
test indecomposable injectives.
For a commutative Noetherian ring \(S\), the same assertions hold
with \(\Hom_S(-,E)\) in place of the character dual, where \(E\) is
any injective cogenerator.
\end{lem}

\begin{proof}
For each finitely presented right module \(U\), a finite presentation
gives the evaluation isomorphism
\begin{equation}\label{eq:dual}
 U\tn_S J^+\ \cong\ \Hom_{S^{\op}}(U,J)^+ .
\end{equation}
In particular \(J^+\) is flat when \(J\) is injective. One may check
this by applying \eqref{eq:dual} to the inclusions of finitely
generated right ideals in \(S\). If \(F\) is flat, \(F^+\) is injective
by Lambek's theorem \cite{Lambek}. The evaluation \(F\to F^{++}\)
is pure \cite{Prest} and its cokernel is flat. These statements
also hold for the indicated duality over a commutative ring.
Indeed, tensor--Hom adjunction gives injectivity of the dual of
a flat module, and the dual of the evaluation splits. Since \(E\)
is a cogenerator, this splitting gives purity.

Iterating these embeddings gives a pure exact coresolution of \(F\)
by duals of injectives. Tensoring with \(Y\) preserves this
coresolution. Apply Lemma~\ref{lem:orth}(i). Finally every injective
right module over a right Noetherian ring is a direct sum of
indecomposable injectives \cite[Theorem~3.48]{Lam}. Its dual is a product, to which
Lemma~\ref{lem:products} applies.
\end{proof}

\section{Finiteness of Ext over the acting ring}\label{sec:finite}

For a bimodule \({}_S U_B\), the group \(\Ext^i_{B^{\op}}(U,N)\)
has a right \(S\)-action by precomposition. The product comparison
of Section~\ref{sec:functors} requires finiteness on precisely this
side. We establish it without choosing a common central subring of
\(S\) and \(B\).

\begin{lem}[Clearing central denominators]\label{lem:denominator}
Let \(B\) be a prime PI ring, \(Z=Z(B)\), \(K=\Frac Z\), and
\(Q=K\tn_Z B\). There are elements \(b_1,\ldots,b_m\in B\) forming
a \(K\)-basis of \(Q\) and an element \(0\ne c\in Z\) such that
\begin{equation}\label{eq:bound}
           cB\subseteq Zb_1+\cdots+Zb_m.
\end{equation}
Consequently \(B_c\) is finite free over \(Z_c\). If \(B\) is
Noetherian, then \(Z_c\) is Noetherian.

If \(U\) is finitely generated as a left \(B\)-module and
\(\lambda_1,\ldots,\lambda_s:K\tn_Z U\to K\) are \(K\)-linear,
then some \(0\ne a\in Z\) satisfies \(a\lambda_i(U)\subseteq Z\)
for every \(i\), using the natural image of \(U\) in \(K\tn_Z U\).
\end{lem}

\begin{proof}
By Posner's theorem in its central localization form
\cite[Theorem~4.1]{Bresar}, the ring \(Q\) is a finite-dimensional
central simple \(K\)-algebra. Choose a basis in \(B\). For each
coordinate function \(\pi_j\), the map \(x\mapsto\pi_j(x)1\) belongs
to \(\End_K(Q)\). Since
\(Q\tn_K Q^{\op}\simeq\End_K(Q)\), each such map is a finite sum
of maps \(x\mapsto rxs\) with \(r,s\in Q\). Clearing the central
denominators in these finitely many expressions gives one \(c\ne0\)
with \(c\pi_j(B)1\subset B\cap K1=Z1\) for every \(j\). This proves
\eqref{eq:bound}. The basis stays independent over \(Z_c\), and any
strictly increasing chain of ideals of \(Z_c\) extends to a strictly
increasing chain in \(B_c\) by faithful flatness.

If \(u_1,\ldots,u_t\) generate \(U\), then \(cU\) lies in the
\(Z\)-span of the \(b_j u_l\). It remains to clear the denominators
of the finitely many values \(\lambda_i(b_j u_l)\).
\end{proof}

\begin{lem}\label{lem:homfinite}
Let \(S\) and \(B\) be Noetherian PI rings, with \(B\) prime.
If \({}_S U_B\) is finitely generated on each side, then
\(\Hom_{B^{\op}}(U,B)\) is a finitely generated right \(S\)-module.
\end{lem}

\begin{proof}
First we justify a reduction on \(U\). Among nonzero subbimodules
choose one for which the pair of left and right annihilators is
maximal in the componentwise order. Both annihilators are prime.
Indeed, if \(I_1I_2\) annihilates this bimodule on the left and
\(I_2\) does not, multiplication by \(I_2\) gives a nonzero
subbimodule annihilated by \(I_1\). Maximality gives the claim, and
the argument on the right is the same. Modulo the two annihilators
each nonzero central element acts injectively, since its kernel would
otherwise increase one of the annihilators. Repeating the construction
in the quotient yields a finite filtration, by the ascending chain
condition on subbimodules.

It suffices to prove the assertion for the factors of this filtration,
by left exactness and right Noetherianity of \(S\). A factor with
nonzero right annihilator has no nonzero map to \(B\), since \(B\)
is prime. Passing to the quotient of \(S\) by the left annihilator,
we may therefore assume that \(S\) is prime and \(U\) is torsion-free
over both centers.

Set \(Z_S=Z(S)\), \(Z_B=Z(B)\), \(K_S=\Frac Z_S\) and
\(V=K_S\tn_{Z_S}U\). The space \(V\) is finite-dimensional over
\(K_S\). Right multiplication on \(U\) defines operators
\(\rho(z)\) on \(V\) for \(z\in Z_B\). Choose
\(z_1,\ldots,z_s\in Z_B\) so that \(\rho(z_j)\) form a basis of
the \(K_S\)-span of these operators. We claim that
\begin{equation}\label{eq:operator}
          a\rho(Z_B)\subseteq \sum_{j=1}^s Z_S\rho(z_j)
          \qquad\text{for some }0\ne a\in Z_S.
\end{equation}
To prove this, take a \(K_S\)-basis of \(V\) in \(U\). The entries
of the matrices of the \(\rho(z)\) have a common denominator by
Lemma~\ref{lem:denominator}, since these operators carry each basis
vector into \(U\). The coordinates with respect to the \(\rho(z_j)\)
are fixed \(K_S\)-linear combinations of the matrix entries.
Clearing the finitely many additional denominators proves
\eqref{eq:operator}.

Put \(H=\Hom_{B^{\op}}(U,B)\). This is a finite left \(B\)-module,
as it embeds in a finite free left module. By \eqref{eq:bound}
applied to \(B\) and a finite set of generators of \(H\), there
are \(0\ne b\in Z_B\) and \(f_1,\ldots,f_t\in H\) with
\(bH\subseteq\sum_i Z_B f_i\). Since \(z f=f\circ\rho(z)\) on \(U\)
for \(z\in Z_B\), equation \eqref{eq:operator} gives
\[
                bHa\subseteq
                 \sum_{i,j}(z_j f_i)S .
\]
Here \((fa)(u)=f(au)\), and we have used the embedding \(U\subset V\).

The right \(S\)-linear map \(f\mapsto bfa\) is injective.
Indeed \(b\) is regular in \(B\), and the injective endomorphism
\(u\mapsto au\) of \(U_B\) becomes an automorphism after tensoring
with \(Q(B)\), since \(U\tn_B Q(B)\) has finite length. Thus
\(f(aU)=0\) implies \(f=0\) by the embedding \(B\subset Q(B)\).
Now \(H\) embeds in a finite right \(S\)-module, as required.
\end{proof}

\begin{prop}\label{prop:extfinite}
Let \(S\) and \(B\) be Noetherian PI rings. If \({}_S U_B\) is
finitely generated on both sides and \(N_B\) is finitely generated,
then
\[
                  \Ext^i_{B^{\op}}(U,N)
\quad\text{is finitely generated over }S\text{ on the right}
\]
for every \(i\geq0\).
\end{prop}

\begin{proof}
Fix \(S\) and argue by Noetherian induction on quotients of \(B\),
proving the assertion for all \(U,N\) and all \(i\) at once. The case
\(B=0\) is immediate.
Suppose \(NI=0\) for some nonzero two-sided ideal \(I\) of \(B\).
The change-of-rings spectral sequence
\cite[Chapter~XVI, \S5]{Cartan} gives
\[
 \Ext^p_{(B/I)^{\op}}\bigl(\Tor^B_q(U,B/I),N\bigr)
      \ \Longrightarrow\ \Ext^{p+q}_{B^{\op}}(U,N).
\]
It is natural in \(U\), so all maps respect the right \(S\)-actions.
Resolving \(U_B\) by finite free modules proves that each Tor is
finite on the right over \(B/I\). Resolving \({}_B(B/I)\) in the
same way proves finiteness on the left over \(S\). Induction and the
finite filtration on each abutment give the result. If \(B\) is not
prime, choose nonzero ideals \(I,J\) with \(IJ=0\) and apply this
argument to \(NI\) and \(N/NI\).

Let \(B\) now be prime. First take \(N=B\). Degree zero is
Lemma~\ref{lem:homfinite}. For \(i>0\), the group
\(H=\Ext^i_{B^{\op}}(U,B)\) is finite on the left over \(B\), by a
degreewise finite free resolution of \(U\). Localizing this resolution
at the nonzero elements of \(Z(B)\) gives
\[
 Q(B)\tn_B H
   \cong\Ext^i_{Q(B)^{\op}}(U\tn_B Q(B),Q(B))=0
\]
by semisimplicity. Hence \(bH=0\) for some nonzero \(b\in Z(B)\).
The sequence \(0\to B\xrightarrow{b}B\to B/bB\to0\) gives a
surjection of right \(S\)-modules
\[
                 \Ext^{i-1}_{B^{\op}}(U,B/bB)\longrightarrow H.
\]
The source is finite over \(S\) by the first case.

Finally, the central torsion submodule of \(N\) is finitely generated,
hence killed by one nonzero central element. We may factor it out.
If the resulting torsion-free module is nonzero, there are positive
integers \(r,s\) such that
\((N\tn_B Q(B))^r\simeq Q(B)^s\), since \(Q(B)\) is simple Artinian.
Clearing denominators on a finite set of generators gives
\[
                 0\longrightarrow N^r\longrightarrow B^s
                    \longrightarrow W\longrightarrow0
\]
with \(W\) central torsion. The long exact sequence and the cases
already proved give the result for \(N\).
\end{proof}

\section{Local duality and Noetherian PI rings}\label{sec:PI}

We continue with the category \(\A\) and the right orthogonal \(\W\)
of Section~\ref{sec:functors}. We adapt the completion argument of
Hua, Li and Zhang \cite[Section~2]{HLZ} to a right \(S\)-object \(Y\).
Here the scalar ring \(S\) acts only on \(Y\). There is no specified
map from \(S\) to \(R\), so we cannot extend scalars on \(P\).
Lemma~\ref{lem:products} will allow us to work entirely with \(Y\).

\begin{prop}\label{prop:central}
Let \(S\) be a commutative Noetherian ring and \(Y\) a right \(S\)-object
of \(\A\). Assume that
\begin{enumerate}
\item[\rm (a)] \(Y^{(\N)}\in\W\),
\item[\rm (b)] \(E^q_M(Y)\) is finitely generated over \(S\) for all
\(M\in\mods R\) and \(q\geq0\).
\end{enumerate}
Then \(Y\tn_S F\in\W\) for every flat \(S\)-module \(F\).
\end{prop}

\begin{proof}
We separate the construction over a completion from the passage back
to \(S\).

\smallskip
\noindent\emph{The \v{C}ech complex.}
For \(a\in S\) the sequence
\[
 0\longrightarrow S^{(\Nzero)}
   \xrightarrow{\,e_i\mapsto e_i-ae_{i+1}\,} S^{(\Nzero)}
   \longrightarrow S[1/a]\longrightarrow0
\]
is pure exact. Thus \(Y\tn_S S[1/a]\in\W\).
Fix a maximal ideal \(\bM=(a_1,\ldots,a_l)\). Write
\[
     C_S=\bigotimes_{i=1}^l [S\longrightarrow S[1/a_i]],
\]
with the factors in degrees \(0,1\). Its terms are finite direct
sums of principal localizations, so \(Y\tn_S C_S\in\W\).

Put \(B=\widehat{S_{\bM}}\). By \cite[Fact~2.3 and the proof
of Lemma~2.4]{HLZ}, the map \(C_S\to B\tn_S C_S\) is a
quasi-isomorphism, since the cohomology of \(C_S\) is
\(\bM\)-power torsion. Its cone is a bounded acyclic complex of
flat modules. Starting at its upper end shows that all its cycles
are flat, so the cone stays acyclic after tensoring with \(Y\).

By the Cohen structure theorem take a surjection of a complete regular
local ring \((T,\bN)\) onto \(B\). Put \(d=\dim T\) and
\(E=E_T(T/\bN)\). Choose generators of \(\bN\) consisting of lifts
of the images of the \(a_i\), together with generators of the kernel.
For the resulting \v{C}ech complex \(C_T\) one has
\[
 B\tn_T C_T\cong B\tn_S C_S,\qquad C_T[d]\simeq E
                        \quad\text{in }\D(T)
\]
where the second assertion is the regular local case of local duality
\cite{BS,Matsumura}. The first assertion follows because a generator
mapping to zero gives the factor \([B\to0]\).
Consequently, for \(Z=Y\tn_S B\), viewed as a right \(T\)-object,
\begin{equation}\label{eq:cech}
                 Z\tn_T C_T[d]\in\W .
\end{equation}
By \eqref{eq:basechange}, \(E^q_M(Z)=E^q_M(Y)\tn_S B\) is finite
over \(B\), hence over \(T\).

\smallskip
\noindent\emph{Using the regular local ring.}
We claim that
\begin{equation}\label{eq:Tflat}
              Z\tn_T G\in\W\qquad(G\text{ flat over }T).
\end{equation}
For any injective \(T\)-module \(I\), take a bounded projective
resolution \(L\to I\). It exists since \(T\) has global dimension \(d\).
There is no restriction on the ranks of its terms. For a free module
\(T^{(\Lambda)}\), Lemma~\ref{lem:products} identifies
\[
 Z\tn_T\Hom_T(T^{(\Lambda)},C_T[d])
       \simeq \dprod_{\lambda\in\Lambda}(Z\tn_T C_T[d])
\]
in \(\D(\A)\). By \eqref{eq:cech} this object belongs to \(\W\).
Passing to summands and then using the finite filtration by the
degrees of \(L\) shows that
\begin{equation}\label{eq:resolution}
                Z\tn_T\Hom_T(L,C_T[d])\in\W .
\end{equation}

The complex \(\Hom_T(L,C_T[d])\) is bounded with flat terms, since
products of flat \(T\)-modules are flat. It represents
\(\mathbf R\Hom_T(I,E)=\Hom_T(I,E)\).
This last module is flat by the evaluation argument of
Lemma~\ref{lem:pass}. For clarity, a bounded complex of flats whose
only cohomology is flat in degree zero can be replaced by that
cohomology even before applying an arbitrary tensor functor. Descend
from the highest degree to see that the degree-zero cycles are flat,
then use flatness of the cohomology to see that the degree-zero
boundaries are flat. Continuing downwards gives purity of all the
short exact sequences used in the good truncations. Applying this
observation to \eqref{eq:resolution} proves
\(Z\tn_T\Hom_T(I,E)\in\W\). The module \(E\) is an injective
cogenerator over the local ring \(T\), so Lemma~\ref{lem:pass} gives
\eqref{eq:Tflat}.

\smallskip
\noindent\emph{Descent to the original ring.}
Let \(J\) be an indecomposable injective \(S\)-module. By Matlis
decomposition \cite{Matlis}, \(J=E_S(S/\bP)\) up to isomorphism.
Choose \(\bM\supseteq\bP\) and use the preceding construction for
this maximal ideal. The module \(J\) is an \(S_{\bM}\)-module.
Faithful flatness over \(S_{\bM}\) embeds \(J\) into \(B\tn_S J\).
Embed this latter module as a \(T\)-module into an injective
\(T\)-module \(I\). By adjunction this gives a \(B\)-linear embedding
\[
                    B\tn_S J\ \lhook\joinrel\longrightarrow\
                        \Hom_T(B,I).
\]
Evaluation at \(1\) recovers the original embedding. The composite
from \(J\) splits over \(S\). Thus \(J^+\) is an \(S\)-direct
summand of
\[
                  \Hom_T(B,I)^+\cong B\tn_T I^+
\]
by \eqref{eq:dual}, since \(B\) is finitely presented over \(T\).
Now \(I^+\) is \(T\)-flat. We obtain \(Y\tn_S J^+\in\W\) from
\eqref{eq:Tflat}, using
\(Y\tn_S(B\tn_T I^+)\cong Z\tn_T I^+\).
Lemmas~\ref{lem:products} and \ref{lem:pass} finish the proof.
\end{proof}

\begin{cor}\label{cor:finitecentral}
Let \(B\) be an algebra finite over a commutative Noetherian ring
\(S\), and \(Y\) a right \(B\)-object in \(\A\).
Suppose \(Y^{(\N)}\in\W\) and that the groups \(E^q_M(Y)\) are
finite right \(B\)-modules for every \(M\in\mods R\) and \(q\geq0\).
Then \(Y\tn_B F\in\W\) for every flat left \(B\)-module \(F\).
\end{cor}

\begin{proof}
The groups in question are finite over \(S\). Every injective right
\(B\)-module \(J\) is a direct summand of \(\Hom_S(B,I)\) for some
injective \(S\)-module \(I\). Use an \(S\)-linear embedding of \(J\)
into \(I\) and adjunction, as above. The evaluation isomorphism
\(\Hom_S(B,I)^+\cong B\tn_S I^+\) respects the left \(B\)-actions.
Hence \(Y\tn_B J^+\) is a summand of \(Y\tn_S I^+\), which belongs
to \(\W\) by Proposition~\ref{prop:central}.
Apply Lemma~\ref{lem:pass} over \(B\).
\end{proof}

\subsection{Noetherian induction on PI quotients}

For the rest of this section suppose that \(R\) is a Noetherian PI ring,
and let \(P,X,\W\) be as in Section~\ref{sec:functors}, with
\(\Hom_R(P,R^{(\N)})\) acyclic. A left action of a ring \(S\) on
\(U_R\) by right module maps gives a right action on \(h^U\) by
precomposition. It is important that we allow \(U\) to change when
passing to a quotient of \(S\).

\begin{prop}\label{prop:PI}
Let \(S\) be a quotient of \(R\), and let \({}_S U_R\) be finite on
both sides. Then
\begin{equation}\label{eq:PI}
                     h^U\tn_S F\in\W
               \qquad(F\text{ flat over }S).
\end{equation}
\end{prop}

\begin{proof}
Put \(Y=h^U\). By Lemma~\ref{lem:ext} and
Proposition~\ref{prop:extfinite},
\begin{equation}\label{eq:Efinite}
 E^q_M(Y)\cong\Ext^q_{R^{\op}}(U,M)
        \quad\text{is finite over }S\text{ on the right}
\end{equation}
for all \(M\in\mods R\). Also \(Y^{(\N)}\in\W\) by
Lemma~\ref{lem:orth}.

We use Noetherian induction on the kernel of \(R\to S\). If a
nonzero ideal \(I\) of \(S\) kills a subquotient bimodule \(V\) of
\(U\), then
\[
      h^V\tn_S F
      \cong h^V\tn_{S/I}\bigl((S/I)\tn_S F\bigr)\in\W
\]
by induction, since extension of scalars preserves flatness.
Short exact sequences of bimodules give short exact sequences in
the reverse direction after applying \(h^{(-)}\) and tensoring with
\(F\). If \(S\) is nonzero and not prime, take nonzero ideals \(I,J\)
with \(IJ=0\) and use \(JU\) and \(U/JU\). The zero ring case is
immediate.

Suppose \(S\) is prime. Choose \(0\ne c\in Z(S)\) as in
Lemma~\ref{lem:denominator}, so that \(S_c\) is finite over the
commutative Noetherian ring \(Z(S)_c\). The union of the kernels
of \(c^r\) on \(U\) stabilizes by left Noetherianity. It is a
subbimodule killed by a power of \(c\). Removing it by induction
allows us to assume that \(c\) is injective on \(U\).

\smallskip
\noindent\emph{The localization.}
The module \(S_c\) is a sequential colimit of copies of \(S\) under
multiplication by \(c\). Its usual telescope presentation is pure
exact. Taking countably many copies of that presentation and tensoring
with \(Y\) proves
\[
             (Y\tn_S S_c)^{(\N)}\in\W ,
\]
since \(\N\times\N\) is countable. By \eqref{eq:basechange} and
\eqref{eq:Efinite}, the groups \(E^q_M(Y\tn_S S_c)\) are finite
over \(S_c\). Corollary~\ref{cor:finitecentral} now gives
\begin{equation}\label{eq:localized}
          Y\tn_S F\in\W\qquad(F\text{ flat over }S_c).
\end{equation}

\smallskip
\noindent\emph{The torsion part.}
Let \(J\) be an injective right \(S\)-module such that every element
is annihilated by a power of \(c\). Put \(F=J^+\) and \(W=Y\tn_S F\).
The exact sequence
\[
             0\longrightarrow U\xrightarrow{c^r} U
               \longrightarrow U/c^rU\longrightarrow 0
\]
gives an exact sequence in \(\A\)
\begin{equation}\label{eq:tower}
  0\longrightarrow h^{U/c^rU}\tn_S F
  \longrightarrow W\xrightarrow{c^r}W\longrightarrow0 .
\end{equation}
The left term belongs to \(\W\) by induction.

We claim that
\begin{equation}\label{eq:zero}
       \holim\bigl(W\xleftarrow{c}W\xleftarrow{c}W
                      \xleftarrow{c}\cdots\bigr)=0 .
\end{equation}
Fix \(M\in\mods R\) and \(q\geq 0\), and let \(V=E^q_M(Y)\).
Equations \eqref{eq:basechange}, \eqref{eq:Efinite} and
\eqref{eq:dual} give
\[
             E^q_M(W)=V\tn_S J^+
                   \cong \Hom_{S^{\op}}(V,J)^+ .
\]
Every map \(V\to J\) is killed by some power of \(c\), since \(V\)
is finitely generated. Thus the direct limit of the sequence of
groups \(\Hom_{S^{\op}}(V,J)\) under multiplication by \(c\) is
zero. The map \(1-\mathrm{shift}\) in its direct-sum telescope is
therefore an isomorphism. Taking character duals gives an
isomorphism \(1-\mathrm{shift}\) on the corresponding product of
the \(E^q_M(W)\). This holds in all degrees, including the trivially
zero negative ones. Applying \(\Hom_{\D(\A)}(h^M,-[q])\) to the
product triangle for \eqref{eq:zero} proves the claim, by bounded
below detection as in Lemma~\ref{lem:products}.

Give the two copies of \(W\) in \eqref{eq:tower} transition maps
\(c\) and \(1\), respectively, from level \(r+1\) to level \(r\).
These maps commute with \(c^{r+1}\) and \(c^r\) and induce transition
maps on the kernels. The homotopy inverse limit of the associated
triangles identifies
\[
        W\simeq
        \left(\holim_{r\ge1}\bigl(h^{U/c^rU}\tn_S F\bigr)\right)[1].
\]
Indeed the middle tower has zero limit by \eqref{eq:zero}, and the
right tower is constant. The kernel tower consists of
objects of \(\W\), so this proves \(W\in\W\).

\smallskip
\noindent\emph{Indecomposable injectives.}
Let \(J\) be an indecomposable injective right \(S\)-module.
If multiplication by \(c\) is injective on \(J\), it is bijective,
since \(c\) is regular in \(S\) and \(J\) is injective. Then \(J\)
is injective over \(S_c\), by restriction of scalars and the fact that
maps between \(S_c\)-modules are \(S_c\)-linear whenever they are
\(S\)-linear. Its character dual is \(S_c\)-flat, so
\eqref{eq:localized} applies.

Otherwise \(\ker(c:J\to J)\) is essential, since \(J\) is uniform.
For \(x\in J\) the kernels of the powers of \(c\) on \(xS\) stabilize,
say at \(r\). Then \((xS)c^r\) meets \(\ker c\) trivially, hence is
zero. Thus \(J\) is \(c\)-power torsion and the preceding argument
applies. Finally use \eqref{eq:Efinite} and Lemma~\ref{lem:pass}.
\end{proof}

\begin{proof}[Proof of Theorem~\ref{thm:A}]
Apply Proposition~\ref{prop:PI} with \(S=R\) and \(U={}_R R_R\).
The object \(h^R\tn_R F\) is \(\til F\), as is seen on finite free
modules and then by filtered colimits. Lemma~\ref{lem:compare}
proves the assertion about flat targets. For every injective right
module \(J\), \(J^+\) is flat and
\[
               (J\tn_R P)^+\cong\Hom_R(P,J^+).
\]
Since character duality detects exactness, the tensor assertion
follows. Taking cycles of totally acyclic complexes gives
\(\GP(R)\subseteq\PGF(R)\), and the opposite inclusion is
\cite[Theorem~4.4]{SS}.
\end{proof}

We shall see in Corollary~\ref{cor:equiv} that the two conclusions
of Theorem~\ref{thm:A} are equivalent to its hypothesis, even when
\(P\) has nonzero homology. First we give an example to illustrate
the scope of the theorem.

\begin{ex}\label{ex:center}
Let \(k\) be a field of characteristic zero, \(S=k[t]\), and let
\(\sigma(t)=t+1\). Write \(S_\sigma\) for \(S\) with its usual left
action and right action \(x\cdot a=x\sigma(a)\). Take the trivial
extension
\[
                    R=S\ltimes(S\oplus S_\sigma).
\]
It is finite free on both sides over \(S\), hence Noetherian.
Every commutator belongs to the square-zero ideal, so
\([x_1,x_2][x_3,x_4]\) is an identity. A central element \((a,b,c)\)
must have \(c=0\) by commuting with \(t\), and \(a=\sigma(a)\) by
commuting with the twisted summand. Conversely these conditions
suffice. Thus \(Z(R)=k\ltimes S\), which is not Noetherian, since
its square-zero ideal has every \(k\)-subspace as an ideal. More
directly, the image of the center in \(S\) is \(k\), so \(R\) cannot
be finite over any central subring. Theorem~\ref{thm:A} applies.
\end{ex}

\section{A periodic complex and two tests for exactness}\label{sec:periodic}

We return to homological indexing. Let \(A\) be any ring, and set
\[
 C=\Z[u,v]/(u,v)^2,\qquad R=A\tn_{\Z}C=A[u,v]/(u,v)^2,
\]
where \(u,v\) are central. The point of adjoining two variables is
that a single periodic complex over \(R\) will record both the Hom
and the tensor conditions on a complex over \(A\).

We use the differential of C.~Zhang \cite[Lemmas~2.5--2.8]{ZhangComm}.
Over a field the K\"unneth formula computes the homology of
the relevant tensor products. To work over an arbitrary ring we first
describe two splittings over \(\Z\).

Let \(\bL\) have the same free \(C\)-module \(L=\bigoplus_{j\ge0}Ce_j\)
in every degree and differential
\[
                \delta e_{2j}=u e_j,\qquad
                \delta e_{2j+1}=v e_j .
\]
As a map of abelian groups, \(\delta\) sends the span of the \(e_i\)
isomorphically onto the span of the \(ue_j,ve_j\) and kills the
latter. Thus \(\bL\) is contractible over \(\Z\).

Put \(C^\vee=\Hom_{\Z}(C,\Z)\) and \(\mathbf{K}=C^\vee\tn_C\bL\).
Write \(\epsilon,\alpha,\beta\) for the basis dual to \(1,u,v\).
In \(\mathbf{K}\) we write \(\alpha_i\) for \(\alpha\tn e_i\), and similarly
for \(\epsilon_i,\beta_i\). The only nonzero differentials of basis
vectors are
\[
              \alpha_{2j}\longmapsto\epsilon_j,\qquad
              \beta_{2j+1}\longmapsto\epsilon_j .
\]
Replace \(\beta_{2j+1}\) by \(\beta_{2j+1}-\alpha_{2j}\) in every
degree. The pairs \(\alpha_{2j}\mapsto\epsilon_j\) now form a direct
sum of contractible two-term complexes. The remaining basis vectors
\(\alpha_{2j+1},\beta_{2j},\beta_{2j+1}-\alpha_{2j}\) have zero
differential. In particular, as a complex of abelian groups,
\begin{equation}\label{eq:zhang}
 \mathbf{K}\cong \mathbf{K}'\oplus\bigoplus_{n\in\Z}\Z^{(\N)}[n],
 \qquad \mathbf{K}'\ \text{contractible}.
\end{equation}
Here \(\Z[n]\) denotes the complex with \(\Z\) in degree \(n\) alone.
It follows that for any complex \(Y\) of abelian groups each of
\(Y\tn_{\Z}\mathbf{K}\) and \(\Hom_{\Z}(\mathbf{K},Y)\) is acyclic if and only if
\(Y\) is acyclic. Indeed these complexes are, up to contractible
summands, sums and products of shifts of \(Y\), respectively.
If \(H_*(Y)\ne0\), then \(Y\tn_{\Z}\mathbf{K}\) has nonzero homology in every
degree.

For a complex \(P\) of projective left \(A\)-modules put
\(\bT(P)=\Tot(P\tn_{\Z}\bL)\), with sums along diagonals.
In every degree we have the same projective \(R\)-module \(G\)
and the same differential
\begin{equation}\label{eq:period}
 G=\bigoplus_{i\in\Z}P_i\tn_{\Z} L,\qquad
 d(p\tn z)=\partial_i p\tn z+(-1)^i p\tn\delta z
                 \quad(p\in P_i).
\end{equation}
Indeed \(P_i\tn_{\Z}C\cong R\tn_A P_i\) is projective, and
\(\bT(P)\) is acyclic by the first splitting. Write
\(M(P)=\coker d\cong\ker d\). We impose no condition on \(H_*(P)\).

\begin{prop}\label{prop:periodic}
With the notation above the following assertions hold.
\begin{enumerate}
\item The complex \(\bT(P)\) is totally acyclic if and only if
\(\Hom_A(P,Q)\) is acyclic for every projective left \(A\)-module \(Q\).
\item The following three conditions are equivalent.
\begin{align*}
 &I\tn_A P\text{ is acyclic for every injective right }A\text{-module }I,\\
 &M(P)\text{ is PGF over }R,\\
 &\Hom_A(P,N)\text{ is acyclic for every }N\in\overline A .
\end{align*}
\item If \(I\) is injective and \(H_*(I\tn_A P)\ne0\), then
\(J=\Hom_{A^{\op}}(R,I)\) is an injective right \(R\)-module and
\(\Tor_i^R(J,M(P))\ne0\) for every \(i\ge1\).
\end{enumerate}
\end{prop}

\begin{proof}
For a left \(A\)-module \(N\) put \(N_C=N\tn_{\Z} C\).
Since \(C\) is finite free over \(\Z\), there is a natural
\(R\)-isomorphism \(N_C\cong\Hom_{\Z}(C^\vee,N)\).
The tensor--Hom adjunctions for complexes give
\begin{equation}\label{eq:periodhom}
\begin{aligned}
 \Hom_R(\bT(P),N_C)
 &\cong \Hom_A(C^\vee\tn_C\bT(P),N)\\
 &\cong \Hom_A(P\tn_{\Z} \mathbf{K},N)\\
 &\cong \Hom_{\Z}(\mathbf{K},\Hom_A(P,N)).
\end{aligned}
\end{equation}
In the first line \(A\) acts on the values of maps out of \(C^\vee\).
The second line uses that \(C^\vee\) is in degree zero. The last
line uses the usual signed interchange of factors. These are
isomorphisms of complexes, with products in the Hom complexes,
and hold also for unbounded \(P\). By \eqref{eq:zhang},
\begin{equation}\label{eq:periodiff}
 \Hom_R(\bT(P),N_C)\text{ is acyclic}
 \quad\Longleftrightarrow\quad
 \Hom_A(P,N)\text{ is acyclic}.
\end{equation}
Taking free \(N\) of every rank proves (i), since the free \(R\)-modules
are precisely the extensions of scalars of free \(A\)-modules, up to
isomorphism, and projectives are their summands.

For a right injective \(I\), coinduction along \(A\to R\) gives an
injective \(J=\Hom_{A^{\op}}(R,I)\cong I\tn_{\Z} C^\vee\).
Associativity gives
\[
 J\tn_R\bT(P)\cong (I\tn_A P)\tn_{\Z}\mathbf{K}.
\]
If \(I\tn_A P\) has nonzero homology, \eqref{eq:zhang} gives
nonzero homology on the left in every degree. Truncating
\(\bT(P)\) at \(G\twoheadrightarrow M(P)\) computes positive Tor,
which proves (iii).

Every injective right \(R\)-module is a summand of a coinduced
module as above. Indeed, embed its restriction in an injective
\(I\) and use adjunction. Thus the first condition of (ii) implies
the second. For the next implication, suppose \(M(P)\) is PGF.
All cycles of \(\bT(P)\) are isomorphic to \(M(P)\), hence are in
\({}^\perp\overline R\) by \cite[Theorem~4.4]{SS}.
For \(N\in\overline A\) we have \(N_C\in\overline R\). In fact
extension of scalars along \(A\to R\) takes \(A\) to \(R\),
preserves pure exact sequences and direct limits, and commutes
with products because \(R_A\) is finite free. Exactness of
\(\Hom_R(\bT(P),N_C)\) now gives the third condition by
\eqref{eq:periodiff}.

Finally, \(I^+\in\overline A\) for every injective right \(I\).
Indeed \(I\) is a summand of a product of copies of the injective
cogenerator \(A^+\), and definable classes are closed under
character double duals by elementary duality
\cite[Theorem~3.4.17]{Prest}. Apply this to \(A^{(\Lambda)}\)
for the index set of the product. Since
\((I\tn_A P)^+\cong\Hom_A(P,I^+)\), the third condition implies
the first.
\end{proof}

The next result puts Theorems~\ref{intro:gp} and~\ref{thm:A} in a common form. In the
first case a bound on the terms of \(P\) suffices. In the second
case one countable free module works for all \(P\).

\begin{cor}\label{cor:equiv}
Let \(P\) be a complex of projective left \(A\)-modules. Assume
one of the following.
\begin{enumerate}
\item[\rm (a)] Each term of \(P\) is generated by fewer than
\(\aleph_\omega\) elements. Take \(\lambda=\aleph_\omega\), or
\(\lambda=\aleph_m\) if \(\aleph_m\), \(m<\omega\), bounds the
numbers of generators in all degrees.
\item[\rm (b)] The ring \(A\) is Noetherian PI. Take \(\lambda=\aleph_0\).
\end{enumerate}
Then the following conditions are equivalent.
\begin{enumerate}
\item \(\Hom_A(P,A^{(\lambda)})\) is acyclic.
\item \(\Hom_A(P,Q)\) is acyclic for every projective \(Q\).
\item \(\Hom_A(P,F)\) is acyclic for every flat \(F\).
\item \(\Hom_A(P,N)\) is acyclic for every \(N\in\overline A\).
\item \(I\tn_A P\) is acyclic for every injective right \(I\).
\end{enumerate}
\end{cor}
\begin{proof}
Proposition~\ref{prop:periodic}(ii) gives (iv) \(\Leftrightarrow\) (v)
over every ring. Also (iv) implies (iii) by Lazard's theorem, and
(iii) implies (ii), which implies (i). In case (b),
Theorem~\ref{thm:A} gives (i) \(\Rightarrow\) (v).

In case (a) assume (i). As in the proof of Theorem~\ref{intro:gp},
add contractible complexes in adjacent degrees to make all terms
free, retaining the given bounds. Fix \(i\) and choose \(m<\omega\)
so that \(P_{i+1}\) has rank at most \(\aleph_m\le\lambda\).
The complex \(\Hom_A(P,A^{(\aleph_m)})\) is acyclic by passage to
a summand. Truncate \(P\) below \(P_{i-1}\) and place \(P_{i-1}\)
in degree zero. The positive Hom cohomology is unchanged up to
reindexing. Apply Proposition~\ref{prop:detection} with \(q=1\)
and \(D=A\). For each finite set of basis elements in \(P_i\) we obtain a
finite set of relations. Any map \(P_i\to A\) killing these relations
agrees with a cocycle on the prescribed basis elements.
That cocycle factors through \(\partial_i\), since \(\Hom_A(P,A)\)
is acyclic. This gives \eqref{eq:matrix} in each degree. The converse
argument of Lemma~\ref{lem:tensor}, which uses only \eqref{eq:matrix},
now proves (v).
\end{proof}

\begin{cor}\label{cor:flatbad}
Let \(X\) be a nonzero flat left \(A\)-module and assume
\begin{equation}\label{eq:invisibility}
       \Ext_A^i(X,A^{(\Lambda)})=0
                     \qquad(i\ge0,\ \Lambda\text{ any set}).
\end{equation}
Let \(P\to X\) be a free resolution. Then the following hold.
\begin{enumerate}
\item For the flat module \(H=\ker(P_0\to X)\) one has
\(\Ext_A^1(X,H)\ne0\).
\item With \(P\) taken without its augmentation, \(M(P)\) is
strongly Gorenstein projective and has infinite Gorenstein flat
dimension over \(R\). If the disjoint union of the bases of the
\(P_i\) has cardinality \(\lambda\), then
\(\mu_R(M(P))=\max(\lambda,\aleph_0)\).
\end{enumerate}
\end{cor}
\begin{proof}
The sequence \(0\to H\to P_0\to X\to0\) is pure since \(X\) is
flat, and is nonsplit by degree zero in \eqref{eq:invisibility}.
For (ii), embed \(A_A\) in an injective \(I\). Flatness embeds
\(X\) in \(I\tn_A X=H_0(I\tn_A P)\). Apply
Proposition~\ref{prop:periodic}(i),(iii). A finite Gorenstein flat
resolution would force eventual Tor vanishing against every injective,
by dimension shifting.

Put \(\tau=\max(\lambda,\aleph_0)\). Since \(L\) has countably infinite rank, the module \(G\) in
\eqref{eq:period} is free of rank \(\tau\). No smaller set generates
it, since every element has finite support. The short exact sequence
\[
               0\longrightarrow M(P)\longrightarrow G
                          \longrightarrow M(P)\longrightarrow0
\]
gives \(\tau\leq 2\mu_R(M(P))\) and \(\mu_R(M(P))\leq\tau\).
As \(\tau\) is infinite this gives equality.
\end{proof}

\subsection{Sharpness over a commutative coherent ring}
We first return to the cochains of Section~\ref{sec:transfer}.
This gives a cyclic example for the failure of
Theorem~\ref{intro:transfer} and determines the first nonzero
Ext group when the index set has cardinality \(\aleph_m\) for finite \(m\).

Let \(k\) be a field, \(\Omega\) an infinite well-ordered set, and
\(\ka=|\Omega|\). Consider
\[
 S=k[y_a\mid a\in \Omega]/(y_a^2-y_a\mid a\in \Omega),\qquad
 \mm=(y_a\mid a\in \Omega),\qquad K=S/\mm .
\]
Write \(y_s=\prod_{a\in s}y_a\) and \(x_T=\prod_{a\in T}(1-y_a)\)
for finite sets, with empty product one. Evaluation on \(\{0,1\}^F\)
identifies the subalgebra in the variables indexed by a finite \(F\)
with a product of copies of \(k\). Indeed the orthogonal idempotents
\(y_s x_{F\setminus s}\), \(s\subseteq F\), sum to one and evaluate
to the point masses. In particular \(S\) is commutative von Neumann
regular, since each element belongs to one of these finite products
of fields.

In characteristic different from two, \(S\) is the group algebra of
\(\bigoplus_\Omega C_2\), via the involutions \(1-2y_a\), and \(K\) is the
trivial module. In that case the vanishing outside the possible
exceptional degree below follows from \cite[Corollary~6.10(1)]{DKLT}.
This is the type of vanishing used in \cite[Corollary~2.4]{ZhangComm}.
The calculation with idempotents works also in characteristic two
and gives nonvanishing in the exceptional degree with a single copy
of \(S\) as target.

\begin{prop}\label{prop:critical}
The \(S\)-module \(K\) is strongly \(\ka\)-presented. For every
nonempty set \(J\), one has \(\Hom_S(K,S^{(J)})=0\) and, for \(p\geq1\),
\[
 \Ext_S^p(K,S^{(J)})\ne0
 \quad\Longleftrightarrow\quad \ka=\aleph_{p-1}.
\]
Moreover,
\(\mm\in\overline S\) and \(\Ext^1_S(K,\mm)\ne0\).
\end{prop}
\begin{proof}
Use the augmented complex
\begin{equation}\label{eq:idemp}
 P_p=\bigoplus_{s\in[\Omega]^p} S y_s,\qquad
 \cdots\longrightarrow P_2\longrightarrow P_1
 \longrightarrow P_0=S\longrightarrow K\longrightarrow0,
\end{equation}
with the alternating sum of the inclusions for deletion of a vertex,
starting with positive sign. Each summand is projective. Restricting
to \(s\subseteq F\) for \(F\) finite and augmenting to
\(S/(y_a:a\in F)\) gives an exact complex. To see this, multiply by
each \(y_U x_{F\setminus U}\). For \(U\ne\varnothing\) we obtain
the augmented simplex on \(U\), contractible by adjoining one fixed
vertex. For \(U=\varnothing\) only the isomorphism in degree zero
to the augmentation survives. Taking the directed colimit proves
exactness of \eqref{eq:idemp}.

As a \(k\)-space, \(S y_s\) has basis
\(\{y_s x_T:T\in\powfin \Omega,\ T\cap s=\varnothing\}\).
On any finite set of variables containing \(s\), set the variables
in \(s\) equal to one and use the square-free monomial basis in the
remaining \(1-y_a\), and then take the union. Hence
\(\Hom_S(P_p,S^{(J)})\) is \eqref{eq:rows} with \(V=k\), label set
\(J\times\powfin \Omega\), and forbidden set \(T\) in label \((j,T)\).
Indeed restriction from a face to \(s\) multiplies by the missing
idempotent, killing exactly the newly forbidden entries. Thus the
differential is precisely \(\delta\).

Lemma~\ref{lem:van} proves vanishing except when \(p\geq1\) and
\(\ka=\aleph_{p-1}\). In the exceptional case use
Lemma~\ref{lem:diag} in degree \(p\), reducing the integral entries to
\(k\). The forbidden sets \(T_v\) may repeat. Enlarge them to pairwise
distinct finite sets \(U_v\subseteq \Omega\setminus v\). Well-order the
labels in type \(\ka\) and at each step choose an unused set
\(T_v\cup\{a\}\) with \(a\notin T_v\cup v\). There are \(\ka\)
choices and fewer than \(\ka\) previous sets. Restrict each label to
the rows avoiding \(U_v\). This commutes with the differential and
preserves every diagonal entry. For a fixed \(j\in J\), insert these
labels in the coordinates \((j,U_v)\), putting all other entries zero.
If the resulting cocycle were a boundary, projecting a primitive to the
chosen labels would contradict Lemma~\ref{lem:free}, applied with the
new forbidden sets. This proves nonvanishing even for \(|J|=1\).

Finally \(\mm=\bigcup_{F\in\powfin \Omega} S(1-x_F)\) is a directed union
of direct summands of \(S\), hence belongs to \(\overline S\).
It needs \(\ka\) generators. For fewer generators the union of their
finite variable sets has size less than \(\ka\). Choose \(a\) outside this union.
Evaluation at \(y_a=1\) and \(y_b=0\) for \(b\ne a\) kills all the
chosen generators but sends \(y_a\) to one. Thus \(\mm\) is not a summand of \(S\), and the
augmentation sequence represents a nonzero element of
\(\Ext_S^1(K,\mm)\).
\end{proof}

\begin{rem}
Let \(\ka=\aleph_m\) with \(m<\omega\). In the same example, vanishing
through degree \(m\) does not imply vanishing in degree one on
\(\overline S\). Moreover, the last degree in \eqref{eq:range} cannot
be omitted for \(q=0\). Indeed, present \(K\) on one generator with
relations \(y_a\), \(a\in \Omega\). For every finite \(F\subseteq \Omega\)
the nonzero element \(x_F\) satisfies the relations in \(F\), whereas
\(\Hom_S(K,S)=0\). This leaves open the optimal upper bound in
Theorem~\ref{thm:finite}.
\end{rem}

\pagebreak[3]
\begin{cor}\label{cor:fail}
For every field \(k\) and every \(\ka\ge\aleph_\omega\), the ring \(S\)
above with \(|\Omega|=\ka\) has a strongly \(\ka\)-presented cyclic module
\(K\) with \(\Ext_S^i(K,Q)=0\) for every projective \(Q\) and all
\(i\ge0\), but \(K\notin{}^\perp\overline S\).
The commutative coherent algebra \(S[u,v]/(u,v)^2\) has a strongly
Gorenstein projective module requiring exactly \(\ka\) generators
and having infinite Gorenstein flat dimension.
\end{cor}
\begin{proof}
No finite \(p\ge1\) satisfies \(\ka=\aleph_{p-1}\). Apply
Proposition~\ref{prop:critical}, using that projectives are summands
of free modules. The algebra is finite free over the coherent ring
\(S\), hence coherent. Indeed, a map between finite free modules
over the algebra has finitely generated kernel already over \(S\).
Since \(K\) is flat, we may apply
Corollary~\ref{cor:flatbad} to a free resolution obtained from
\eqref{eq:idemp} by adding contractible free complexes of rank
\(\ka\) in adjacent degrees. This gives the stated number of generators.
\end{proof}

The failure of Noetherianity here is unavoidable for commutative
rings by \cite{HLZ}. To obtain a Noetherian example we retain
\eqref{eq:invisibility} and replace the ring of idempotents by
a domain. Its commuting variables will come in finite sets of
unbounded size. Relations between different sets will force the
ascending chain condition.

\section{A Noetherian quantum torus of infinite rank}\label{sec:torus}

Partition the positive integers into successive intervals
\(I_1,I_2,\ldots\) with \(|I_n|=n\). For each pair \(i<j\) from
different intervals take a distinct indeterminate \(q_{ij}\). Write
\(\mathcal Q\) for this set of indeterminates. Let \(\calU\) be any
further set of independent indeterminates, disjoint from \(\mathcal Q\),
and put
\[
                   k=\Q(\mathcal Q\cup\calU).
\]
The choice of \(\calU\) will matter only in Section~\ref{sec:vanishing}.
Let \(A\) be the \(k\)-algebra generated by invertible elements \(X_i\),
with defining relations for \(i<j\)
\begin{equation}\label{eq:quantum}
      X_iX_j=
      \begin{cases}
        X_jX_i,& i,j\text{ in the same interval},\\
        q_{ij}X_jX_i,& i,j\text{ in different intervals}.
      \end{cases}
\end{equation}

Let \(\Gamma=\bigoplus_{i\ge1}\Z e_i\). For \(g\in\Gamma\), let \(X^g\)
be the ordered monomial with exponents \(g_i\). There is a basis
\(\{X^g:g\in\Gamma\}\), with multiplication
\[
   X^g X^h=\alpha(g,h)X^{g+h},\qquad
   \alpha(g,h)=\prod_{\substack{i<j\\q_{ij}\in\mathcal Q}}
                       q_{ij}^{-g_jh_i}.
\]
The formula is associative by bimultiplicativity and gives the
normal form by reordering any word. Write
\(\chi(g,h)=\alpha(g,h)\alpha(h,g)^{-1}\), so that conjugation
by \(X^g\) multiplies \(X^h\) by \(\chi(g,h)\). For a subgroup
\(H\subseteq\Gamma\) write
\[
                       A_H=\bigoplus_{h\in H}k X^h .
\]
The algebra \(A\) is a domain, by taking leading terms for a
translation-invariant total order on \(\Gamma\). For \(H\) of
finite rank, a basis of \(H\) exhibits \(A_H\) as an iterated
skew Laurent extension by automorphisms, so \(A_H\) is a Noetherian
Ore domain. We use the usual Ore localization facts as in \cite{MR}.
The issue is to prove the ascending chain condition after adjoining
all the remaining variables.

\subsection{Modules over a smaller torus}

\begin{lem}\label{lem:drop}
Let \(H\) have positive finite rank. For any finite family of nonzero
elements \(f_1,\ldots,f_r\) of \(A_H\), there is a direct summand
\(H_0\) of corank one in \(H\) such that every \(A_H/f_iA_H\) is
finite as a right \(A_{H_0}\)-module. Consequently any finitely
generated torsion right \(A_H\)-module is finite over such a smaller
torus.
\end{lem}

\begin{proof}
Choose an integral linear form on \(H\) avoiding the finitely many
hyperplanes defined by differences of distinct exponents in the
support of any one \(f_i\). Divide by the gcd of its values to obtain
a surjection \(\ell:H\to\Z\). Put \(H_0=\ker\ell\), choose \(t\)
with \(\ell(t)=1\), and set \(y=X^t\). In the skew Laurent ring
\(A_H=A_{H_0}[y^{\pm1}\mathord{\,};\sigma]\), write
\(f_i=\sum_{j=p}^q y^j a_j\) with coefficients on the right.
The two end coefficients are scalar multiples of monomials and
hence units. If \(p=q\) the quotient is zero. Otherwise the relations
\(f_i y^m=0\) in the quotient express each highest power in terms of
the preceding \(q-p\) powers, and each lowest power in terms of the
next \(q-p\) powers. The automorphism only replaces the end
coefficients by other units. Hence \(1,y,\ldots,y^{q-p-1}\)
generate the quotient over \(A_{H_0}\). Apply this to nonzero
annihilators of a finite set of torsion generators to get the last
assertion.
\end{proof}

Fix a positive integer \(m\) and write
\[
 \Gamma=L\oplus L',\qquad
 L=\bigoplus_{i\in I_1\cup\cdots\cup I_m}\Z e_i ,
 \qquad B=A_L,
\]
where \(L'\) uses all later intervals. For a proper direct summand
\(H\) of \(L\), let \(T=A_H\) and \(K=Q(T)\). We describe the
localization that will be used in the next two lemmas.

Each monomial \(X^a\) for \(a\in L\) normalizes \(T\). The nonzero
elements of \(T\) therefore form an Ore set on both sides of \(B\).
For example, to clear a right denominator against a finite sum of
monomials one moves the denominator past the monomials, and chooses
a common nonzero right multiple in \(T\) of the finitely many
conjugated denominators. Denote the localization by \(B_H\).
It is the subring of \(Q(B)\) generated by \(B\) and \(K\).
For a right \(B\)-module \(N\), localization has underlying space
\(N_K=N\tn_T K\). In this description the monomial action is
\begin{equation}\label{eq:action}
          (z\tn a)X^t=zX^t\tn\bigl((X^t)^{-1}a X^t\bigr)
                 \qquad(t\in L,\ a\in K).
\end{equation}
In particular the action is semilinear over \(K\).
Localization is exact, its kernel on \(N\) consists of the elements
annihilated by some nonzero member of \(T\), and it commutes with
direct sums.

\subsection{Separation of twists}

For \(g\in L'\) let \(\sigma_g\) be conjugation by \(X^g\). It
restricts to an automorphism of \(B\) preserving \(T\), hence acts
on \(B_H\) and \(K\). If \(V\) is a right \(B_H\)-module,
\(V^{\sigma_g}\) denotes its twist, with action \(z\cdot b=z\sigma_g(b)\).

\begin{lem}\label{lem:twists}
If \(0\ne V\) is a right \(B_H\)-module of finite dimension over \(K\),
then \(V\not\cong V^{\sigma_g}\) for \(0\ne g\in L'\).
In particular the family \(V^{\sigma_g}\), \(g\in L'\), consists
of pairwise nonisomorphic modules.
\end{lem}

\begin{proof}
Suppose an isomorphism exists, and write its underlying map as \(\Phi\).
Then \(\Phi(zb)=\Phi(z)\sigma_g(b)\). Choose an integral linear
form \(\ell:L\to\Z\) vanishing on \(H\) and an element \(t\in L\)
with \(\ell(t)=1\). This is possible because \(H\) is a proper
direct summand. The map \(\Psi(z)=zX^t\) is invertible. Both maps
are semilinear over \(K\), and
\begin{equation}\label{eq:scaling}
                    \Phi\Psi=\chi(g,t)\Psi\Phi .
\end{equation}

Choose \(j\) with \(g_j\ne0\). Give \(q_{ij}\) weight \(\ell(e_i)\)
for all \(i\) indexing the chosen basis of \(L\), with this one fixed
\(j\). Each such pair joins two different intervals. Give every
other indeterminate weight zero. The minimum weight of a nonzero
polynomial, extended to fractions by subtraction, defines a valuation
\(\nu\) on \(k\). Indeed, the lowest weight components of two
polynomials have nonzero product. For any \(a\in L\) we have
\[
                  \nu(\chi(g,a))=-g_j\ell(a).
\]
In particular the value is zero on \(H\), and it is nonzero at \(t\).

All multiplication constants for monomials in \(B\) have value zero.
The formula
\begin{equation}\label{eq:gauss}
           \nu\left(\sum_{h\in H} a_h X^h\right)
                         =\min_{a_h\ne0}\nu(a_h)
\end{equation}
defines a multiplicative valuation on \(T\). To check multiplicativity,
in each factor take the largest exponent among those of minimal
value for a fixed ordered group structure on \(H\). Their sum occurs
from a unique pair of terms of minimal total value at that exponent.
Contributions of higher value cannot cancel it. The valuation extends
to \(K\) by \(\nu(ab^{-1})=\nu(a)-\nu(b)\), using common right
denominators. Both \(\sigma_g|_K\) and conjugation by \((X^t)^{-1}\)
preserve it. For the first automorphism use \(\ell(H)=0\), and for
the second use the fact that \(t\) and \(H\) lie in \(L\).

Choose a right \(K\)-basis of \(V\) and set
\(w(z)=\min_i\nu(z_i)\) in these coordinates, with \(\nu(0)=+\infty\).
For each of \(U=\Phi,\Psi\) there is a constant \(c_U\) such that
\[
                 |w(Uz)-w(z)|\le c_U\qquad(0\ne z\in V).
\]
Indeed a semilinear map of this kind is a valuation-preserving
coordinate automorphism followed by a matrix. The minimum valuation
of the nonzero matrix entries gives a lower bound on the change in
\(w\). Apply the same argument to the inverse for the upper bound.

Both maps are \(k\)-linear. Thus
\eqref{eq:scaling} gives
\[
             \Phi^n\Psi^n=\chi(g,t)^{n^2}\Psi^n\Phi^n .
\]
Evaluating \(w\) on both sides at any nonzero vector yields
\(
 n^2|g_j|\le 2n(c_\Phi+c_\Psi)
\)
for every \(n\ge1\), a contradiction. The last assertion follows by
twisting back, since \(\sigma_{g_1}\sigma_{g_2}=\sigma_{g_1+g_2}\).
\end{proof}

\subsection{The ascending chain condition}

\begin{prop}\label{prop:induce}
With \(B=A_L\) as above, let \(H\subsetneq L\) be a direct summand.
If a right \(B\)-module \(N\) is finitely generated over \(T=A_H\),
then \(N\tn_B A\) is a Noetherian right \(A\)-module.
\end{prop}

\begin{proof}
We induct on the rank of \(H\), keeping \(L\) fixed. Induction
from \(B\) to \(A\) is exact since \(A\) is free over \(B\) on
the left. Thus the assertion passes from the factors of a finite
filtration to the module itself.

The \(T\)-torsion submodule \(\ker(N\to N_K)\) is \(B\)-stable
by \eqref{eq:action} and is finite over \(T\), since \(T\) is
right Noetherian. For positive rank it is finite over a torus
of smaller rank by Lemma~\ref{lem:drop}. The smaller subgroup
is also a direct summand of \(L\). In rank zero a torsion module
is zero. Thus, in either case, the assertion for torsion modules
is already available, and we may assume that \(N\) embeds in \(N_K\).

The space \(N_K\) has finite dimension over \(K\), so it has finite
length over \(B_H\). Intersect a composition series with \(N\).
Every intersection localizes onto the corresponding term of the
series, since every vector can be multiplied on the right by a
single nonzero element of \(T\) to put it in \(N\). The successive
factors of the intersected series are \(T\)-torsion-free, being
submodules of the corresponding simple factors. They are finite over
\(T\). We can therefore assume \(V=N_K\) is simple over \(B_H\).

Put \(W=N\tn_B A\). The left \(B\)-basis \((X^g)_{g\in L'}\) of \(A\)
gives, on restriction to \(B\), and then on localization,
\begin{equation}\label{eq:induced}
     W\big|_B\cong\bigoplus_{g\in L'}N^{\sigma_g},
       \qquad
     W_K\cong\bigoplus_{g\in L'}V^{\sigma_g}.
\end{equation}
In the first isomorphism the copy indexed by \(g\) sends \(z\) to
\(z\tn X^g\). In the second, localization of that copy is identified
with the twist by sending \(z\tn a\) to \(z\tn\sigma_g(a)\).
In particular \(W\to W_K\) is injective.

Let \(0\ne W'\subseteq W\) be an \(A\)-submodule.
Then \(W'_K\ne0\). By Lemma~\ref{lem:twists}, the right side of
\eqref{eq:induced} is a sum of pairwise nonisomorphic simple
\(B_H\)-modules. Every nonzero submodule of this sum contains a
whole summand. Indeed it contains a simple submodule, and a nonzero
projection of that simple submodule onto a summand is an isomorphism,
forcing all its other projections to vanish.

We spell out the descent from this observation. Choose \(0\ne z\)
in the copy of \(N\) indexed by such a summand. Its image in \(W_K\)
lies in \(W'_K\), so \(zs\in W'\) for some \(0\ne s\in T\).
This follows by clearing a denominator and using \(W\subset W_K\).
The element \(zs\) is still in that copy and is nonzero. Right
multiplication by \((X^g)^{-1}\) now shows that \(N'=W'\cap N\)
is nonzero, where \(N\) denotes the identity summand. Simplicity
gives \(N'_K=V\), so \(N/N'\) is \(T\)-torsion. The torsion case
already proved shows that \((N/N')\tn_B A\) is Noetherian. It
surjects onto \(W/W'\), because \(W'\) contains \(N'A\).

We have proved that \(W/W'\) is Noetherian for every nonzero \(W'\).
An ascending chain in \(W\) stabilizes upon passing to the quotient
by its first nonzero member, unless the chain is identically zero.
This proves the induction, including its rank-zero case.
\end{proof}

\begin{thm}\label{thm:domain}
The algebra \(A\) of \eqref{eq:quantum} is a simple two-sided
Noetherian domain with center \(k\), and it does not satisfy a
polynomial identity.
\end{thm}

\begin{proof}
Let \(0\ne f\in A\), and choose a finite union of initial intervals
such that \(f\in B=A_L\). By Lemma~\ref{lem:drop}, \(B/fB\) is
finite over \(A_H\) for a proper direct summand \(H\) of \(L\).
Proposition~\ref{prop:induce} gives
\[
                   A/fA\cong (B/fB)\tn_B A
                  \quad\text{Noetherian over }A .
\]
Every nonzero right ideal contains such an \(fA\), and is therefore
finitely generated. The opposite algebra has the same presentation
with each parameter replaced by its inverse. The inverses are again
independent indeterminates generating the same rational function
field. This proves left Noetherianity as well.

For \(0\ne a\in\Gamma\), choose \(j\) in an interval beyond the
support of \(a\). Then
\(\chi(e_j,a)=\prod_i q_{ij}^{-a_i}\ne1\) by independence.
A central element can therefore have only its constant term.
Given a nonzero two-sided ideal, choose an element with a minimal
number of monomials and multiply by a unit so that its constant
term is \(1\). If there were any other exponent in its support,
conjugation by such an \(X_j\) followed by subtraction would give
a nonzero element of smaller support in the ideal. This proves
simplicity. Finally \(A\) has infinite dimension over its center,
so Posner's theorem rules out a polynomial identity.
\end{proof}

\section{Vanishing against free modules}\label{sec:vanishing}

We now specify the unused parameters in the coefficient field. Let
\[
          \calU=\coprod_{i\ge1}\calU_i,\qquad
          |\calU_i|=\aleph_i .
\]
Only the strict increase of the infinite cardinals and their
independence as sets of indeterminates will be used. In particular
the construction is in ZFC. We first prove a commutative calculation
that will be applied to one interval of \eqref{eq:quantum} at a time.

\subsection{Specialization at an unused parameter}

For \(i\ge1\) put
\[
 S_i=k[x_i^{\pm1}],\qquad
 L_i=S_i[(x_i-a)^{-1}\mid a\in\calU_i].
\]
For \(n\ge1\) define the commutative rings
\[
 B_n=S_1\tn_k\cdots\tn_k S_n,\qquad
 C_n=L_1\tn_k\cdots\tn_k L_n .
\]
Thus \(C_n\) is a localization of \(B_n\).

\begin{prop}\label{prop:special}
For every set \(\Lambda\) and every \(n\ge1\) one has
\begin{equation}\label{eq:grade}
          \Ext^j_{B_n}(C_n,B_n^{(\Lambda)})=0
                    \qquad (0\le j<n).
\end{equation}
\end{prop}

\begin{proof}
For \(n=1\) each element of \(L_1\) is divisible by \(x_1-a\) for
every \(a\in\calU_1\). A nonzero Laurent polynomial has only
finitely many nonzero roots, so no nonzero element of \(S_1^{(\Lambda)}\)
has this divisibility property. This proves the assertion in degree
zero.

Assume \(n>1\) and put \(N=B_n^{(\Lambda)}\). Tensoring free
resolutions of \(C_{n-1}\) over \(B_{n-1}\) and of \(L_n\) over
\(S_n\), over the field \(k\), gives a free \(B_n\)-resolution of
\(C_n\). Applying Hom into \(N\) gives the first-quadrant spectral
sequence
\begin{equation}\label{eq:ss}
 E_2^{p,q}=\Ext_{S_n}^p\bigl(L_n,\Ext_{B_{n-1}}^q(C_{n-1},N)\bigr)
       \ \Longrightarrow\ \Ext_{B_n}^{p+q}(C_n,N).
\end{equation}
Here one first takes cohomology in the \(B_{n-1}\)-direction, using
projectivity of the terms in the \(S_n\)-resolution. In particular,
no finiteness of their ranks is needed.

The module \(N\) is free over \(B_{n-1}\), so the induction hypothesis
annihilates the rows \(q<n-1\). For total degrees less than \(n\)
the only remaining term is
\[
             \Hom_{S_n}(L_n,H),\qquad
             H=\Ext_{B_{n-1}}^{n-1}(C_{n-1},N).
\]
We show that
\begin{equation}\label{eq:intersection}
                     \bigcap_{a\in\calU_n}(x_n-a)H=0 .
\end{equation}

Let \(0\ne\xi\in H\). Write
\(k_0=\Q(\bigcup_{i<n}\calU_i)\) and
\(B_0=k_0[x_1^{\pm1},\ldots,x_{n-1}^{\pm1}]\).
The analogous localization \(C_0\) of \(B_0\) at the elements
\(x_i-a\), \(i<n,\ a\in\calU_i\), has cardinality at most
\(\kappa=\aleph_{n-1}\). It has a free \(B_0\)-resolution of rank
at most \(\kappa\) at each step. Indeed a free module of this rank
has cardinality at most \(\kappa\), so the same bound holds for each
successive kernel. Extending scalars from \(k_0\) to \(k\) gives a
free resolution \(P_\bullet\) of \(C_{n-1}\) over \(B_{n-1}\) with
all differential matrices defined over \(B_0\).

Choose a cocycle \(f:P_{n-1}\to N\) representing \(\xi\). Each basis
vector has image supported on finitely many coordinates of \(\Lambda\),
each containing a Laurent polynomial with only finitely many
coefficients. Each coefficient is a rational function in finitely
many indeterminates. In total these images use at most \(\kappa\)
indeterminates, even when \(|\Lambda|>\kappa\). Choose
\(a\in\calU_n\) outside this set. Write \(k'\) for the field
generated over \(\Q\) by all our indeterminates except \(a\).
Then \(a\) is transcendental over \(k'\), \(k_0\subseteq k'\),
and the matrix entries of \(f\) are defined over \(k'\).

We claim that the class of \(f\) remains nonzero under the map
\[
 H\longrightarrow
       \Ext_{B_{n-1}}^{n-1}(C_{n-1},B_{n-1}^{(\Lambda)})
                    \quad\text{induced by }x_n\mapsto a .
\]
Suppose that the evaluated cocycle is \(g\partial_{n-1}\), where
\(g:P_{n-2}\to B_{n-1}^{(\Lambda)}\). The powers \(a^m\), \(m\in\Z\),
are linearly independent over \(k'\). By extending a vector space
basis choose a \(k'\)-linear map
\[
        \rho:k\longrightarrow k[x_n^{\pm1}],\qquad
                       \rho(a^m)=x_n^m\quad(m\in\Z).
\]
On each basis vector of \(P_{n-2}\), apply \(\rho\) coefficientwise
to its image under \(g\), retaining the Laurent monomials in the
first \(n-1\) variables and the coordinates of \(\Lambda\). Extend
these values \(B_{n-1}\)-linearly to obtain \(\til g:P_{n-2}\to N\).
The operation on coefficients commutes with multiplication by
elements of \(B_0\). Therefore on every basis vector of \(P_{n-1}\)
it takes \(g\partial_{n-1}\) to \(\til g\partial_{n-1}\). By our choice of \(a\), it also recovers every entry of \(f\) from
its evaluation. We deduce that \(f=\til g\partial_{n-1}\), a
contradiction. Only \(k'\)-linearity of \(\rho\) is needed here.

The evaluation kills \((x_n-a)H\), so \(\xi\notin(x_n-a)H\).
This proves \eqref{eq:intersection}. Since multiplication by every
\(x_n-a\) is invertible on \(L_n\), the image of any map \(L_n\to H\)
is contained in this intersection. The remaining term of
\eqref{eq:ss} vanishes, proving \eqref{eq:grade}.
\end{proof}

\subsection{Passing from one interval to the whole algebra}

The subalgebras \(B_n\) arising from distinct intervals are not
nested in \(A\). We will apply Proposition~\ref{prop:special} afresh
to one interval for each value of \(n\). The following elementary
change-of-rings observation explains why restriction to such a
subalgebra gives vanishing over \(A\).

\begin{lem}\label{lem:shift}
Let \(B\subseteq A\) be a unital inclusion of rings such that
\[
              A=\bigoplus_{\gamma\in\Omega} w_\gamma B ,
\]
where the \(w_\gamma\) are units normalizing \(B\), and one of them
is \(1\). Let \(V,N\) be left \(A\)-modules and \(n\ge1\).
If \(\Ext^j_B(V,N)=0\) for \(0\le j<n\), then
\(\Ext^j_A(V,N)=0\) for the same range of \(j\).
\end{lem}

\begin{proof}
Consider the class of \(A\)-modules \(Y\) whose restriction to \(B\)
is a direct sum of copies of \(V|_B\). For each such \(Y\) there is
an exact sequence of left \(A\)-modules
\begin{equation}\label{eq:indresolution}
  0\longrightarrow K_Y\longrightarrow A\tn_B Y
                  \xrightarrow{\mu_Y}Y\longrightarrow0 ,
            \qquad \mu_Y(a\tn y)=ay .
\end{equation}
The summands \(w_\gamma B\) are \(B\)-bimodules. Multiplication
identifies each \(w_\gamma B\tn_B Y\) with \(Y\) as a left
\(B\)-module. Its inverse sends \(y\) to
\(w_\gamma\tn w_\gamma^{-1}y\), which is \(B\)-linear by normalization.
Thus the restriction of \(\mu_Y\) is the sum map
\(Y^{(\Omega)}\to Y\). Its kernel is a direct sum of copies of \(Y\)
indexed by all but the identity summand, so \(K_Y\) lies in the same
class.

Since \(A_B\) is free, induction takes free resolutions to free
resolutions. Adjunction and the hypothesis give
\[
     \Ext^j_A(A\tn_B Y,N)\cong\Ext^j_B(Y,N)=0 \qquad(0\le j<n).
\]
Here Ext in its first variable takes a direct sum to a product.
Degree zero for \(Y\) follows from the surjectivity of \(\mu_Y\).
For \(1\le j<n\), \eqref{eq:indresolution} gives
\(\Ext_A^j(Y,N)\cong\Ext_A^{j-1}(K_Y,N)\).
Induction on \(j\) for the entire class, followed by \(Y=V\),
proves the lemma.
\end{proof}

\begin{thm}\label{thm:vanish}
For \(A\) of \eqref{eq:quantum} over the field specified in this
section, let \(D=Q(A)\). Then
\begin{equation}\label{eq:vanish}
               \boxed{\Ext_A^j(D,A^{(\Lambda)})=0
                       \qquad(j\geq0,\ \Lambda\text{ any set}).}
\end{equation}
\end{thm}

\begin{proof}
Fix \(n\ge1\), identify \(B_n\) with the subalgebra generated by the
units from \(I_n\) and their inverses in increasing order, and put
\(N=A^{(\Lambda)}\). The ordered monomials outside the interval
form a basis of \(A\) on either side over \(B_n\). In particular
\(N\) is free over \(B_n\). By Proposition~\ref{prop:special},
\[
                   \Ext^j_{B_n}(C_n,N)=0\qquad(0\le j<n).
\]
The embedding \(B_n\to D\) extends to \(C_n\), since all elements
inverted in \(C_n\) are nonzero in the domain \(A\). Hence \(D\) is
a left \(C_n\)-module. For any left \(C_n\)-module \(V\), the same
vanishing holds with \(V\) in place of \(C_n\). To see this, take
a surjection from a free \(C_n\)-module onto \(V\). Hom vanishes
by left exactness, and successively higher degrees up to \(n-1\)
vanish by dimension shifting along a free \(C_n\)-resolution,
viewed over \(B_n\). Thus
\[
                   \Ext^j_{B_n}(D,N)=0\qquad(0\le j<n).
\]
The monomials outside \(I_n\) normalize \(B_n\) by
\eqref{eq:quantum}. Lemma~\ref{lem:shift} proves
\(\Ext_A^j(D,N)=0\) in the same range.
For a given \(j\) choose \(n>j\).
\end{proof}

\subsection{The two cardinal bounds}

\begin{proof}[Proof of Theorem~\ref{thm:B}]
Let \(A\) be the simple Noetherian domain of
Theorem~\ref{thm:domain}, with the coefficient field of this section,
and let \(D=Q(A)\). Since a Noetherian domain is a two-sided Ore
domain, \(D\) is flat on both sides by Ore localization \cite{MR}.
Theorem~\ref{thm:vanish} gives \eqref{eq:invisibility} for \({}_A D\).
Choose a free resolution \(P\to D\), and set
\[
                 R=A[u,v]/(u,v)^2=A\oplus Au\oplus Av .
\]
The ring \(R\) is free of rank three over \(A\) on both sides, so
each one-sided ideal is finitely generated on the corresponding
side. Since \(A\) embeds in \(R\), the ring \(R\) is noncommutative. By
Corollary~\ref{cor:flatbad} the module \(M=M(P)\) is strongly
Gorenstein projective. Part~(iii) of
Proposition~\ref{prop:periodic} gives the asserted Tor groups
with \(J=\Hom_{A^{\op}}(R,I)\) for any injective right module
\(I\) containing \(A_A\). In particular \(M\notin\GF(R)\).

We now choose \(P\) more precisely. The field \(k\) has cardinality
\(\aleph_\omega\), since it is generated over \(\Q\) by that many
indeterminates and each rational function uses only finitely many
of them. Since \(\Gamma\) is countable and every right fraction
uses just two elements of \(A\),
\[
                 |k|=|A|=|D|=|R|=\aleph_\omega .
\]
A free module of rank at most \(\aleph_\omega\) over \(A\) has
cardinality at most \(\aleph_\omega\). Taking a generator for each
element of \(D\), and then for each element of each successive
kernel, gives a resolution in which the disjoint union of the bases has size
\(\aleph_\omega\). Corollary~\ref{cor:flatbad} gives
\(\mu_R(M)=\aleph_\omega\).

To see that both bounds are necessary, let \(B\) be any two-sided
Noetherian ring. By Theorem~\ref{intro:gp}, a Gorenstein projective
outside \(\GF(B)\) needs at least \(\aleph_\omega\) generators.
If \(|B|<\aleph_\omega\), choose \(m<\omega\) with
\(|B|\le\aleph_m\). By the Gruson--Jensen bound
\cite[Theorem~7.10]{GJ}, every flat left \(B\)-module has
projective dimension at most \(m+1\). Thus a totally acyclic
complex of projectives stays acyclic under Hom into flats, by
dimension shifting. The character dual of every injective right
\(B\)-module is flat since \(B\) is right Noetherian. Character
duality now gives \(\GP(B)=\PGF(B)\), as required.
\end{proof}

\begin{cor}\label{cor:samesize}
For the single ring \(R\) of Theorem~\ref{thm:B} one has
\[
 \{\mu_R(Y):Y\text{ strongly Gorenstein projective},\
                  \Gfd_R Y=\infty\}
       =\{\lambda:\lambda\text{ a cardinal},\ \lambda\ge\aleph_\omega\}.
\]
None of these modules admits a filtration by Gorenstein projectives
each generated by fewer than \(\aleph_\omega\) elements.
\end{cor}
\begin{proof}
For \(\lambda\ge\aleph_\omega\), add to \(P\) the complex
\(A^{(\lambda)}\xrightarrow{1}A^{(\lambda)}\) in degrees \(1,0\)
with zero augmentation on the new summand. Corollary~\ref{cor:flatbad}
gives the required module. The converse and the filtration assertion
follow from Theorems~\ref{intro:gp} and~\ref{thm:filtration}.
\end{proof}

\begin{cor}\label{cor:simplesize}
The simple domain \(A\) already gives a counterexample to the
extension of Theorem~\ref{intro:transfer} to \(\aleph_\omega\),
with the regular module as target. More precisely,
\[
 \mu_A(D)=\aleph_\omega,\qquad
 \Ext_A^{\ge1}(D,A^{(\Lambda)})=0\quad\text{for every set }\Lambda,
 \qquad D\notin{}^\perp\overline A .
\]
\end{cor}
\begin{proof}
By Corollary~\ref{cor:flatbad}(i) there is a flat module \(H\)
with \(\Ext_A^1(D,H)\ne0\). As \(H\in\overline A\), this proves
the last assertion. If \(D\) had fewer than \(\aleph_\omega\)
generators, then it would be strongly \(\aleph_m\)-presented for
some \(m<\omega\), by left Noetherianity. Theorem~\ref{intro:transfer}
and \eqref{eq:vanish} would give a contradiction. The upper bound
follows from \(|D|=\aleph_\omega\).
\end{proof}

The ring \(R\) has only one prime ideal, namely \(Au+Av\). Indeed,
this ideal has square zero and its quotient is simple. Commuting
with \(A\) gives \(Z(R)=k\oplus ku\oplus kv\).
Thus even a Noetherian ring with an Artinian center and just one
prime ideal can have a Gorenstein projective module of infinite
Gorenstein flat dimension.

\end{document}